\documentclass[11pt]{article}
\ifdefined\pdfinfoomitdate\pdfinfoomitdate=1\relax\fi
\usepackage[letterpaper,margin=1in]{geometry}
\usepackage{amsmath,amssymb,amsthm}
\usepackage{booktabs}
\usepackage{float}
\newfloat{algorithm}{tbp}{loa}
\floatname{algorithm}{Algorithm}
\usepackage[labelfont=bf,font=small]{caption}
\usepackage{microtype}
\usepackage[hidelinks]{hyperref}
\usepackage{xcolor}
\usepackage{tikz}
\usetikzlibrary{decorations.pathreplacing}

\newtheorem{proposition}{Proposition}
\newcommand{\Aut}{\operatorname{Aut}}
\newcommand{\J}{\mathcal J}
\newcommand{\Ptwenty}{2{,}318{,}349{,}898{,}859{,}360{,}533{,}546{,}006{,}682{,}188{,}851{,}320{,}190{,}219}
\newcommand{\Ttwenty}{2{,}444{,}993{,}644{,}239{,}788{,}020{,}763{,}559{,}347{,}254{,}270{,}305{,}422{,}234}

\newcommand{\affineconstant}{18{,}816{,}143{,}183{,}492{,}388{,}184{,}833{,}225{,}289{,}524{,}409{,}194{,}910{,}701}
\newcommand{\topoffset}{126{,}643{,}745{,}380{,}427{,}487{,}217{,}552{,}665{,}065{,}418{,}985{,}232{,}015}

\title{\bf The number of labeled partial orders and topologies on 20 points}
\author{Rafael Ayala\thanks{\texttt{rayala@us.es}}\\
{\small Department of Computer Science and Artificial Intelligence, Universidad de Sevilla, Seville, Spain}}
\date{}

\begin{document}
\maketitle

\begin{abstract}
The number of labeled partial orders, or equivalently labeled $T_0$ topologies,
on a set of twenty points is
\[
  P(20)=\Ptwenty.
\]
The Stirling transform gives $T(20)=\Ttwenty$ labeled topologies in all.
Our previous computation for nineteen points already supplied all but one term in the
Ern\'e--Stege formula for $P(20)$. The missing term, $G(17,3)$, counts
the ways to choose a partially ordered set (poset) on seventeen labeled
points and an ordered triple of its downward closed subsets. The same
subset may occur more than once. To evaluate the sum, we distinguish two
cases according to the number of minimal points, those with no point
strictly below them. If just one point is minimal, deleting it leaves a
sixteen-point poset, and the sums needed for this case are known
from the nineteen-point computation. For posets with at least two minimal
points, we specify a pair of them and start with a poset on the other
fifteen points. A fixed
number of passes over its downward closed subsets counts all ways to
adjoin the two specified minimal points and choose an ordered triple
of downward closed subsets of the resulting poset. When three or more points are minimal, the same
poset occurs for several choices of the pair. Inclusion--exclusion over
larger sets of specified minimal points counts each triple just once.
We check $P(20)$ and $G(17,3)$
against congruences derived from counts on fewer points. Counting posets
fixed by specified permutations gives two further checks on $P(20)$,
modulo $49$ and $625$. A table of partial
sums permits reconstruction of both numbers from the residues of the individual
blocks of the computation.
\end{abstract}

\section{Introduction}

A topology on a finite set $X$ is a family of subsets of $X$ satisfying
two rules. The family contains the empty set and $X$ itself. Whenever two
subsets belong to the family, so do their union and their intersection.
The subsets in the family are called \emph{open} in this topology.
For example, on $X=\{a,b,c\}$, if $\{a,b\}$ and $\{b,c\}$ are open,
then their intersection $\{b\}$ must also be open. Their union is $X$
itself. The five sets $\varnothing$, $\{b\}$, $\{a,b\}$, $\{b,c\}$
and $X$ form a topology.

For the two-point set $X=\{a,b\}$, the only subsets besides $\varnothing$
and $X$ are the singletons $\{a\}$ and $\{b\}$. Either singleton alone,
both, or neither can be open. These four choices give all the topologies
on $X$.
For instance, in $\{\varnothing,\{a\},X\}$ the only open singleton is
$\{a\}$. The three sets are nested, so the union of any two is the
larger of the two and their intersection is the smaller.

This topology can also be described by a partial order on its two points.
The only open set containing $b$ is $\{a,b\}$, while $a$ also occurs on
its own in the open set $\{a\}$. Placing $a$ below $b$, written $a<b$,
records this dependence. A set together with a partial order on it is
called a \emph{partially ordered set}, or \emph{poset}.

To recover the topology from the order, we take as open the subsets of
$X$ that are \emph{downward closed}. A subset is downward closed if,
whenever it contains a point $y$, it also contains every point below $y$
in the order. In our example, no point lies below $a$, so $\{a\}$ is
downward closed. The subset $\{b\}$ fails the condition because it omits
$a$, which lies below $b$. The downward closed subsets are therefore
$\varnothing$, $\{a\}$ and $X$, exactly the open sets of the original
topology.

Reversing the order to $b<a$ makes $\{b\}$ the only open singleton in
the associated topology. If $a$ and $b$ are incomparable, neither has a
point below it, so both singletons are open. This accounts
for all three partial orders on $\{a,b\}$. In the fourth topology
neither singleton is open, so $a$ and $b$ belong to exactly the same
open sets.

Every finite topology partitions its points into blocks. Two points are
in the same block exactly when they belong to the same open sets. Each
open set is therefore a union of whole blocks. For example, the topology
$\{\varnothing,\{a,b\},X\}$ on $X=\{a,b,c\}$ has two blocks,
$B=\{a,b\}$ and $C=\{c\}$. On the set of blocks $\{B,C\}$, the three
open sets become $\varnothing$, $\{B\}$ and $\{B,C\}$, respectively.
The open set $\{B\}$ distinguishes $B$ from $C$, although no open set
on $X$ distinguishes $a$ from $b$.

In general, a collection of blocks is open when its union is open in the
original topology. This defines a topology on the set of blocks. A
topology is called $T_0$ if, for each pair of distinct points, some open
set contains exactly one of them. The topology on the blocks is always
$T_0$, since points in different blocks differ in their membership in
at least one original open set.
The original topology is $T_0$ precisely when every block is a singleton.

As in the two-point example, the open sets on the blocks determine a
partial order. For blocks $B,C$, the relation $B\le C$ means that every
open set containing $C$ also contains $B$. For the fixed partition
$B=\{a,b\}$, $C=\{c\}$, the only possible open sets besides
$\varnothing$ and $X$ are $B$ and $C$. At least one of these two must be
open, since otherwise all three points would belong to a single block.
If $B$ is the only additional open set, the order is $B<C$. If $C$ is
the only addition, the order is $C<B$. If both are open, the blocks are incomparable.
Thus this one partition gives three topologies, one for each of the three
partial orders on $\{B,C\}$.

For any fixed partition, an order on the blocks gives a topology on the
original set. A union of blocks is open exactly when it contains $B$
whenever it contains $C$, for every pair $B<C$ in the order. For
instance, when $B=\{a,b\}$ lies below $C=\{c\}$, the smallest open
set containing $B$ is $\{a,b\}$, while the smallest one containing
$C$ is all of $\{a,b,c\}$.

In a finite topology, the open sets containing a given block $C$ form a
finite family. Intersecting the sets in this family one at a time gives
an open set at each step, since the intersection of two open sets is open.
The result is the smallest open set containing $C$. A block $B$ belongs
to this smallest open set exactly when every open set containing $C$
also contains $B$. This is the definition of $B\le C$. The smallest
open set containing $C$ is therefore the union of $C$ and all the blocks
strictly below it.

Taking unions of these smallest open sets gives the whole topology.
For example, when the two blocks $B$ and $C$ are incomparable, each
block is its own smallest open set. The possible unions are
$\varnothing$, $B$, $C$ and $B\cup C$. In general, every open set
contains the smallest open set of each of its blocks. The union of
these smallest open sets covers every block of the original open set
and contains no point outside it. Conversely, any union of smallest open
sets is open.

In a labeled topology on $[n]$, the points are the integers $1,\ldots,n$.
Once the partition is fixed, each block is identified by the elements it
contains. For example, $\{1,2\}<\{3\}$ and $\{3\}<\{1,2\}$ count
as different orders on the same two blocks. For $k$ blocks the number
of orders is $P(k)$, the number of partial orders on a set of $k$
distinguishable elements. Each order gives one topology with that
partition. There are $S(n,k)$ partitions of $[n]$ into $k$ nonempty
blocks, so the total number $T(n)$ of labeled topologies is
\begin{equation}\label{eq:stirling}
 T(n)=\sum_{k=0}^n S(n,k)P(k).
\end{equation}
The sequences
$P(n)$ and $T(n)$ are \texttt{A001035} and \texttt{A000798},
respectively~\cite{OEIS}.
At $n=2$, the partition into two singleton blocks gives the three topologies
from partial orders. Putting both points in one block gives the fourth.
Since the counts through nineteen points are known and $S(20,20)=1$,
$P(20)$ is the only new term needed for $T(20)$.

Ern\'e and Stege~\cite{ErneStege} related labeled counts to the numbers of
antichains in smaller posets. Heitzig and Reinhold~\cite{HeitzigReinhold}
generated the unlabeled posets on fourteen points and obtained the labeled
count through sixteen. Brinkmann and McKay~\cite{BrinkmannMcKay} generated the
unlabeled posets on sixteen points and obtained the labeled counts on seventeen
and eighteen. For nineteen points~\cite{Ayala19}, the remaining sum in the
Ern\'e--Stege formula could be found by inserting a single point into
fifteen-point posets. Applying this last procedure one size higher would visit
$4{,}483{,}130{,}665{,}195{,}087$ unlabeled sixteen-point posets. There are
$68{,}275{,}077{,}901{,}156$ on fifteen points, a factor of about 66 fewer.
For $P(20)$ the only missing term is $G(17,3)$, the total number of
ways to choose a poset on seventeen labeled points and an ordered triple
of its downward closed subsets. We obtain this number by enumerating
posets on at most fifteen points.

A point is \emph{minimal} if no point lies strictly
below it. If there is just one minimal point $x$, then $x$ lies below
every other point. Deleting $x$ leaves a sixteen-point
poset $R$. Adjoining $x$ to each downward closed subset of $R$ gives all
the nonempty downward closed subsets of the original poset. The empty set
is one more choice. Thus if $R$ has $d$ downward closed subsets, the
original poset has $(d+1)^3$ ordered triples. Any of the seventeen points
can be $x$. For each choice we sum $(d+1)^3$ over all $R$.
Expanding the cube gives $1+3d+3d^2+d^3$, and the nineteen-point
computation already supplies the sums of all four terms.

For posets with at least two minimal points, we first count the triples
in those posets in which two particular points, say $1$ and $2$, are
minimal. Such a poset is determined by the order on the other fifteen
points and by which of them lie above $1$ and which lie above $2$. This
gives a construction starting on fifteen points. If a point $y$ is
placed above $1$, every point above $y$ must also be above $1$. The same
rule applies independently to $2$.

Every pair gives the same count by relabeling. Adding the counts for all
pairs includes every poset with at least two minimal points. If a poset
has exactly three minimal points, however, each ordered triple of its
downward closed subsets occurs once for each of the three pairs among those points.
Counts with three or more specified minimal points correct these
repetitions. They require orders on at most fourteen remaining points.
Combining the corrected count with the contribution from a single
minimal point gives $G(17,3)$. The Ern\'e--Stege formula then gives
$P(20)$, and the Stirling transform gives $T(20)$.

\section{Method}\label{sec:method}

The missing term for $P(20)$ is $G(17,3)$, the number of ways to choose
a labeled seventeen-point poset and an ordered triple of its downward
closed subsets. A unique minimal point lies below every other point, so
adjoining it to the downward closed subsets on the other sixteen points
gives all the nonempty ones. The known sixteen-point counts therefore
supply this part of the sum. For the posets with at least two minimal
points we compute sixteen counts, one for each $r=2,3,\ldots,17$.
For each $r$ we count the triples in all posets in which points
$1,\ldots,r$ are minimal. Other points may also be minimal. Relabeling
gives the same count for any choice of $r$ points. To sum over all
choices, we therefore multiply this one count by $\binom{17}{r}$.

The first count, for $r=2$, starts with an order on the other fifteen
points. We choose which of them lie above point $1$ and which lie above
point $2$. Summing over pairs counts
each triple once for every pair of minimal points in its poset. Two
minimal points give one such pair, three give three pairs, and four
give six. For example, suppose $1$ and $2$ are minimal in a poset $P$.
The count for $\{1,2\}$ includes every ordered triple of downward closed
subsets of $P$. If $3$ is also minimal in $P$, each of those same
triples appears again in the count for $\{1,3\}$. To measure the
overlap between the two counts, we therefore take all posets in which
$1,2,3$ are minimal and count each of their triples once.

If $1,2,3$ are the only minimal points of $P$, each triple also occurs
in the count for $\{2,3\}$. Of the three copies in the sum over pairs, we need only
one. We therefore subtract twice the count for $\{1,2,3\}$ and do the
same for every set of three points. If $P$ has exactly four minimal
points, each triple is counted once for each of six pairs. It also occurs in four of
the subtractions, one for each choice of three of the four points.
Adding back three copies for the set of four leaves
$6-2\cdot4+3=1$ copy of each triple.
Proposition~\ref{prop:minima} gives the inclusion--exclusion formula
that combines all sixteen counts. Each uses the same construction on
$17-r$ remaining points. For $r=3$ we start with an order on fourteen
points and adjoin the three specified minima. At $r=17$ every point
must be minimal, so the only possible poset is the one in which no two
distinct points are comparable.

\subsection{The missing moment}\label{sec:moment}

An \emph{order ideal}, or simply an \emph{ideal}, of a poset $Q$ is a
downward closed subset. If it contains $y$, it contains every $x\le y$.
For example, the three open sets of the chain $a<b$ in the introduction
are its three ideals. Together, all the ideals of $Q$, ordered by
inclusion, form its \emph{ideal lattice} $\J(Q)$. In this lattice the
meet of two ideals is their intersection and their join is their union.
The number of ideals of $Q$ is $d(Q)=|\J(Q)|$.
Every ideal is determined by its maximal elements, which form an antichain.
Conversely, taking all points below or equal to a member of an antichain
gives its ideal. Thus $d(Q)$ also counts the antichains,
including the empty one. The moment
\begin{equation}\label{eq:moment}
 G(m,k)=\sum_{Q\text{ on }[m]}d(Q)^k
       =\sum_{Q\in\mathcal P_m}\frac{m!}{|\Aut Q|}\,d(Q)^k
\end{equation}
counts the ways to choose a labeled poset and an ordered $k$-tuple of its
ideals. Repetitions are allowed. In the second sum $\mathcal P_m$ contains one representative of each
isomorphism class. The group $\Aut Q$ consists of the permutations of its
points that preserve the order. Dividing by its size counts all the different
labelings of this one shape. On two points the chain has two labelings and
three ideals, and the antichain has one labeling and four ideals. Hence
$G(2,3)=2\cdot3^3+4^3=118$. The zeroth moment is $P(m)$.

\begin{figure}[tbp]
\centering
\begin{tikzpicture}[x=0.85cm,y=0.54cm,>=stealth,font=\small,
  known/.style={rectangle,draw=blue!60!black,fill=blue!15,minimum size=7.5pt,inner sep=0pt},
  old/.style={rectangle,draw=green!45!black,fill=green!19,minimum size=7.5pt,inner sep=0pt},
  new/.style={rectangle,draw=black,fill=orange!78,minimum size=8.5pt,inner sep=0pt},
  unused/.style={rectangle,draw=gray!50,fill=gray!9,minimum size=7.5pt,inner sep=0pt}]
  \foreach \x in {0,...,7}{\foreach \y in {0,...,7}{
    \fill[gray!40] (\x,\y) circle (1pt);}}
  \draw[->] (-0.55,-0.42)--(7.9,-0.42) node[right,font=\scriptsize] {$m$ (points)};
  \draw[->] (-0.55,-0.42)--(-0.55,8.05) node[above,font=\scriptsize] {$k$ (power)};
  \foreach \x in {0,...,7} {
    \pgfmathtruncatemacro{\m}{13+\x}
    \node[below,font=\scriptsize] at (\x,-0.46) {$\m$};}
  \foreach \k in {0,...,7} \node[left,font=\scriptsize] at (-0.59,\k) {$\k$};
  \draw[blue!55!black,semithick] (-0.35,7.35)--(7.25,-0.25);
  \draw[gray!70,dashed] (-0.35,6.35)--(6.25,-0.25);
  \foreach \x/\y in {0/7,1/6,2/5} \node[known] at (\x,\y) {};
  \node[old] at (3,4) {};
  \node[old] at (3,3) {};
  \node[new] at (4,3) {};
  \draw[->,orange!70!black,thick] (3.27,3)--(3.78,3);
  \foreach \x/\y in {5/2,6/1,7/0} \node[unused] at (\x,\y) {};
  \begin{scope}[shift={(9,6.1)},font=\scriptsize]
    \node[known] at (0,0) {};
    \node[anchor=west] at (0.28,0) {from histograms of ideal counts};
    \node[old] at (0,-1.05) {};
    \node[anchor=west] at (0.28,-1.05) {from the $19$-point harvest};
    \node[new] at (0,-2.10) {};
    \node[anchor=west] at (0.28,-2.10) {$G(17,3)$, computed here};
    \node[unused] at (0,-3.15) {};
    \node[anchor=west] at (0.28,-3.15) {absent from the sum};
  \end{scope}
\end{tikzpicture}
\caption{The right-hand end of the moment diagonal for $20$ points. A square
at $(m,k)$ stands for $G(m,k)$. Each poset on $m$ labeled points contributes
the number of its ideals raised to the $k$th power. The solid diagonal has $m+k=20$.
Its blue squares continue to the upper left, ending at $G(0,20)$.
Both green squares were computed in the $19$-point harvest. The upper one,
$G(16,4)$, lies on the new diagonal. The lower one, $G(16,3)$, was the last
required term of the preceding diagonal (dashed). The square immediately
to its right is $G(17,3)$, the one missing entry for $20$ points.}
\label{fig:diagonal}
\end{figure}
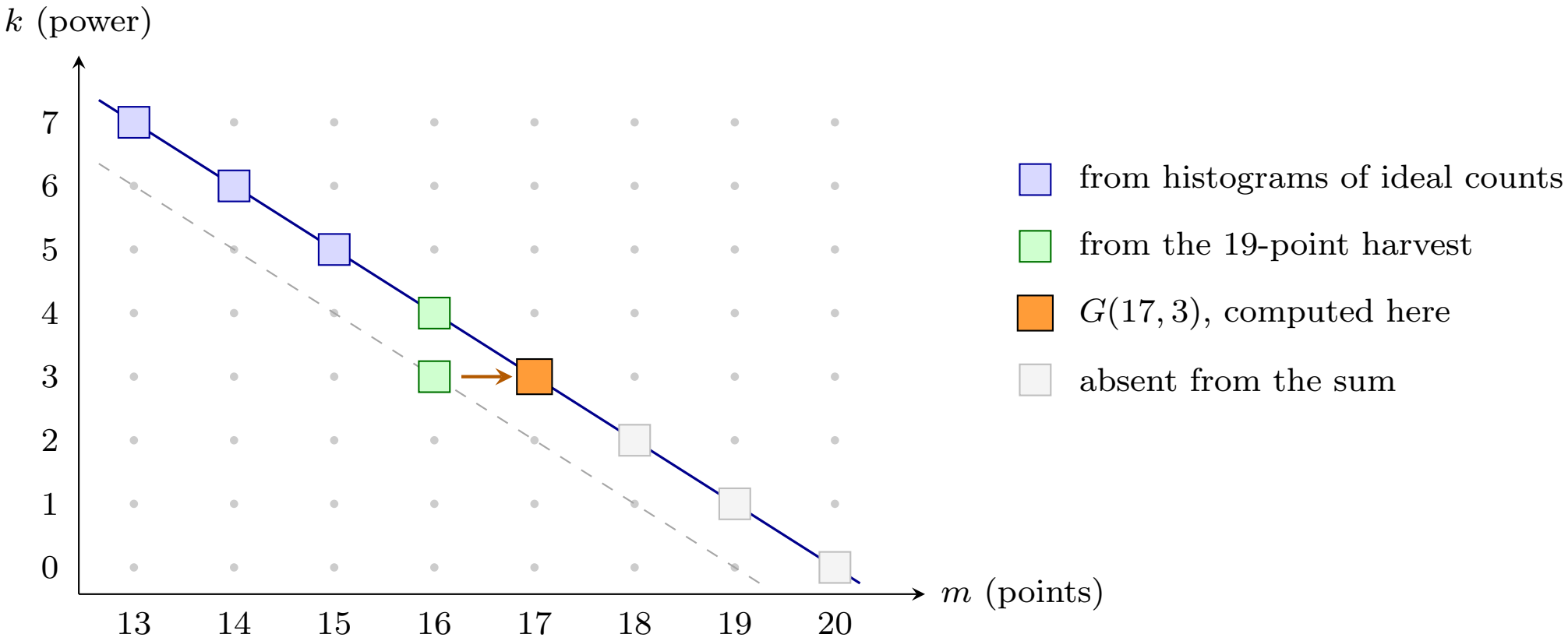

The reduction of Ern\'e and Stege~\cite{ErneStege,Ayala19} uses a single
diagonal of this array of moments,
\begin{equation}\label{eq:reduction}
 P(N)=\binom{N+1}{2}P(N-1)
 -\sum_{m=0}^{N-3}(-1)^{N-m}\binom{N-1-m}{2}\binom Nm G(m,N-m).
\end{equation}
Figure~\ref{fig:diagonal} shows the part of the diagonal that matters for
twenty points. For $m\le15$, the histograms from our nineteen-point
computation~\cite{data19} give
the number $h_m(d)$ of labeled $m$-point posets with $d$ ideals. Multiplying
each histogram entry by $d^{20-m}$ and summing recovers $G(m,20-m)$. The
accompanying moment table lists $G(16,4)$, calculated from one-point insertions. The last entry
is $G(17,3)$. Its coefficient is $\binom{20}{3}=1140$, whereas that of
$G(16,4)$ is $-3\binom{20}{4}=-14535$. Substitution of the known inputs gives
\begin{equation}\label{eq:affine}
 P(20)=1140\,G(17,3)-A,\qquad
 A=\affineconstant.
\end{equation}
Here $A$ collects the lower moments and the term $210P(19)$ with the sign
indicated in~\eqref{eq:affine}.

\subsection{Counting by the set of minimal points}\label{sec:minima}

The objects counted by $G(17,3)$ are quadruples $(P,I_1,I_2,I_3)$,
where $P$ is a poset on $[17]$ and $(I_1,I_2,I_3)$ is an ordered
triple of its ideals. Each quadruple must be counted once. A poset with a
unique minimal point is determined by the choice of that point and
the order on the other sixteen points. The known moments on sixteen
points give the contribution from this case. For every remaining
poset we can set aside a pair of minimal points and work with the order
on the other fifteen. A poset with more than two minimal points,
however, offers several choices of pair.

\begin{figure}[!htbp]
\centering
\begin{tikzpicture}[x=1cm,y=1cm,>=stealth,
  pt/.style={circle,fill=black,inner sep=1.7pt},
  mn/.style={circle,draw=black,fill=orange!80,inner sep=2.2pt},
  rel/.style={->,thick,shorten >=1.5pt,shorten <=1.5pt},
  title/.style={font=\small\itshape}, lab/.style={font=\scriptsize}]
  \begin{scope}
    \node[title] at (0,1.68) {one minimum};
    \node[mn] (a) at (0,0.14) {};
    \node[pt] (b) at (-0.52,1.02) {}; \node[pt] (c) at (0.52,1.02) {};
    \draw[rel] (a)--(b); \draw[rel] (a)--(c);
    \node[lab] at (0,-0.40) {unique-minimum term};
    \node at (0,-1.00) {$1$};
  \end{scope}
  \begin{scope}[shift={(4.6,0)}]
    \node[title] at (0,1.68) {two minima};
    \node[mn] (a) at (-0.52,0.14) {}; \node[mn] (b) at (0.52,0.14) {};
    \node[pt] (c) at (0,1.02) {};
    \draw[rel] (a)--(c); \draw[rel] (b)--(c);
    \node[lab] at (0,-0.40) {one marked pair};
    \node at (0,-1.00) {$\binom{2}{2}=1$};
  \end{scope}
  \begin{scope}[shift={(9.2,0)}]
    \node[title] at (0,1.68) {three minima};
    \foreach \x/\i in {-0.70/1,0/2,0.70/3}
      \node[mn,label={[font=\scriptsize]above:$\i$}] at (\x,0.44) {};
    \node[lab] at (0,-0.40) {$\{1,2\},\ \{1,3\},\ \{2,3\}$};
    \node at (0,-1.00) {$\binom{3}{2}-2\binom{3}{3}=1$};
  \end{scope}
\end{tikzpicture}
\caption{Three posets on three points. Orange dots are the minimal
points and arrows point upwards in the order. The bottom line shows
how often each ordered triple of ideals is counted. On the left the
poset is counted under its unique minimal point. In the middle there
is one pair to mark. On the right each triple of ideals occurs for
all three pairs and once for the set $\{1,2,3\}$. Subtracting twice
the count for that set leaves one copy of each triple.}
\label{fig:minima}
\end{figure}
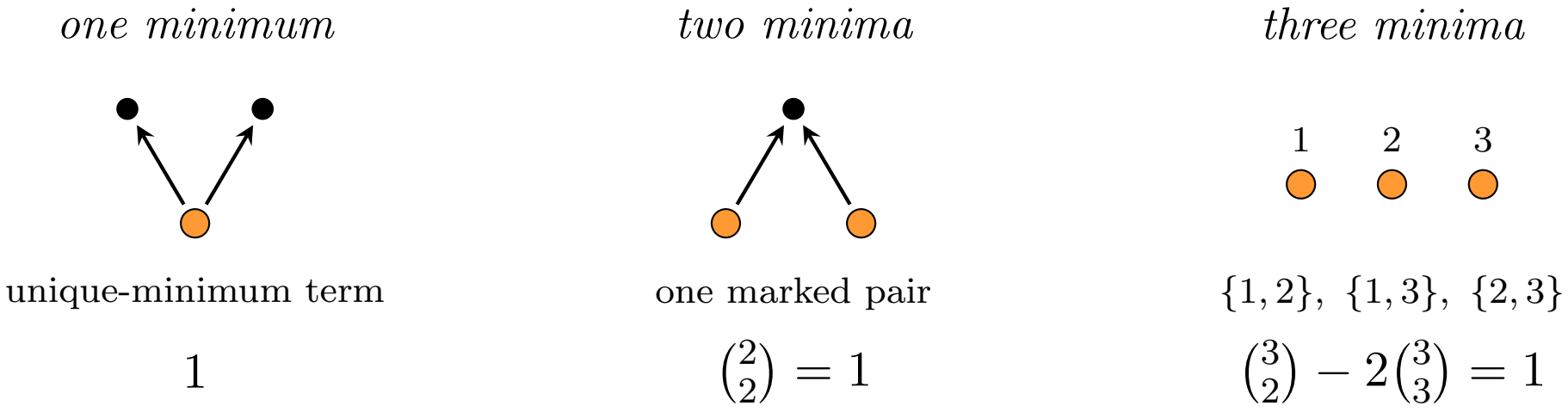

Figure~\ref{fig:minima} illustrates the count on three points.
On $\{1,2,3\}$, a count restricted to posets in which
$1$ and $2$ are minimal misses every poset whose only minimal points
are $1$ and $3$. To cover every poset with at least two minimal
points, we allow each of the pairs $\{1,2\}$, $\{1,3\}$ and
$\{2,3\}$. For a given pair we count all ordered triples of ideals
in every poset in which both points of the pair are minimal.
Renaming the points shows that the three counts are equal, so we
need only compute the count $F_2(3)$ for $\{1,2\}$. Point $3$ can
lie above neither of these points, above $1$ alone, above $2$ alone,
or above both. These four posets have $8,6,6,5$ ideals, respectively
(Figure~\ref{fig:two-minima}). Summing the cubes gives
$F_2(3)=8^3+2\cdot6^3+5^3=1{,}069$.

Adding the three pair counts gives $3F_2(3)$. A poset with exactly
two minimal points occurs only for its own pair, as in the middle
drawing of Figure~\ref{fig:minima}.
The antichain on the right occurs for all three pairs. It is the
only poset on these points in which all three are minimal, so its
$8^3=512$ ordered triples make up the entire count $F_3(3)$.
Subtracting $F_3(3)$
from each pair count leaves the triples of posets with exactly that
pair minimal. Adding the antichain's triples back once then gives
\[
 3\bigl(F_2(3)-F_3(3)\bigr)+F_3(3)
 =3F_2(3)-2F_3(3)=2{,}183 .
\]

\begin{samepage}
The pairs in the three-point example are the case $r=2$ of the
following count. Fix any set $S$ of $r$ points of $[n]$, where
$2\le r\le n$. We call the points in $S$ \emph{marked}. For this
one set $S$, we count all ordered triples of ideals in every poset
in which the marked points are minimal. Other points may also be minimal.

For example, if $1$ and $2$ are minimal in a poset, exchanging the
names $2$ and $3$ gives a poset in which $1$ and $3$ are minimal.
The same exchange in each of the three ideals gives an ordered triple
for the renamed poset. Exchanging the names again recovers the
original poset and triple, so the two pairs give equal counts.
More generally, a permutation of $[n]$ carries any set of $r$ points
to $\{1,\ldots,r\}$, so the count for one fixed set depends only on $r$.
We denote this count by $F_r(n)$. Since each poset supplies $d(P)$
choices for each of the three positions,
\[
 F_r(n)=\sum_{\substack{P\text{ on }[n]\\
                      \text{every point of }S\text{ minimal in }P}}d(P)^3,
 \qquad |S|=r .
\]
In the computation we use $S=\{1,\ldots,r\}$ for convenience.
Summing over all $\binom nr$ choices of $S$ gives $\binom nr F_r(n)$.\par
\end{samepage}

Fix a poset $P$ on $[n]$ and one ordered triple $(I_1,I_2,I_3)$ of
its ideals. Together they should contribute once to $G(n,3)$. Suppose
the minimal points of $P$ are exactly $a,b,c$. The sum over pairs,
$\binom n2 F_2(n)$, counts the same $(P,I_1,I_2,I_3)$ three times,
once for $\{a,b\}$, once for $\{a,c\}$ and once for $\{b,c\}$.
The sum over three-element sets, $\binom n3 F_3(n)$, counts it just
once, for $\{a,b,c\}$. Subtracting $2\binom n3 F_3(n)$ from the
pair sum therefore removes the two extra copies. If $P$ has exactly
two minimal points, $(P,I_1,I_2,I_3)$ occurs only for their pair
and for no three-element set, so its one copy remains.

Suppose instead that the minimal points of $P$ are exactly $a,b,c,d$.
Each of their six pairs counts $P$ with the chosen ideals
$(I_1,I_2,I_3)$. To leave one copy, we would need to remove five.
There are also four ways to choose three of the minimal points,
one for each point left out. Subtracting twice the sum over
three-element sets therefore removes eight copies of the same
$(P,I_1,I_2,I_3)$. Its contribution so far is $6-8=-2$.
We have subtracted three copies too many.

In the sum over four-element sets, $\binom n4 F_4(n)$, only the set
$\{a,b,c,d\}$ counts this poset with these ideals. No set of five
or more points can count it, since only four points are minimal.
If the four-element sum has multiplier $w$, the final contribution
of $(P,I_1,I_2,I_3)$ is therefore $-2+w$. Counting it once requires
$-2+w=1$, so $w=3$.

The same reasoning determines each multiplier in turn. For a poset
with exactly $r$ minimal points, the multipliers for smaller sets
have already been determined. There is just one way to mark all $r$
minimal points, and no larger set can be marked. The multiplier
for sets of size $r$ must therefore supply exactly what is needed
to bring the contribution of the poset and its chosen ideals to one.
Proposition~\ref{prop:minima} shows that this multiplier is $(-1)^r(r-1)$.

Throughout, the ground set stays fixed. On $[17]$ we compute one
count for each $r=2,\ldots,17$. For example, to compute $F_4(17)$ we
choose $S=\{1,2,3,4\}$ and allow any of the other thirteen points to
be minimal too.

Deleting the marked points leaves a poset $Q$ on the other $m=n-r$
points, called the \emph{core}. To calculate $F_r(n)$ we start with
these smaller posets. For a fixed $Q$, the only comparisons to
recover are those that place a marked point below a core point.
Indeed, the marked points are pairwise incomparable, and nothing
can lie below any of them. If a marked point lies below $a$ in the
core, it must also lie below every $b$ with $a<b$ in $Q$. Thus the
core points above it form an upward closed subset, or \emph{upset},
of $Q$. Any upset, including the empty set, is possible. Choosing
one independently for each marked point determines the whole poset
$P$. Conversely, $P$ determines both $Q$ and the upset above each
marked point.

For this one core, let $H_r(Q)$ be the sum of $d(P)^3$ over all
these extensions. Renaming the points of $Q$ carries its extensions
and their ideals along with it, so the value of $H_r(Q)$ depends
only on the shape of $Q$. We visit one representative of each
isomorphism class of $m$-point cores. While that representative is
fixed, we use its ideals to evaluate $H_r(Q)$. We then multiply by
the number of distinct orders of that shape on the $m$ remaining
points. As in~\eqref{eq:moment}, this number is $m!/|\Aut Q|$.
Adding over the representatives gives
\begin{equation}\label{eq:core}
 F_r(n)=\sum_{Q\in\mathcal P_m}\frac{m!}{|\Aut Q|}\,H_r(Q),
 \qquad m=n-r .
\end{equation}

The factor $m!/|\Aut Q|$ in~\eqref{eq:core} accounts for the
orders on the unmarked points while $S$ stays fixed. For example,
in computing $F_2(17)$ we keep $S=\{1,2\}$ for every fifteen-point
core. Once this sum is complete, multiplying by $\binom{17}{2}=136$
accounts for all pairs. It remains to combine the counts for
different sizes of marked set so that each poset and triple occurs once.

\begin{proposition}\label{prop:minima}
For $n\ge1$,
\begin{equation}\label{eq:minima}
 G(n,3)=n\sum_{j=0}^3\binom3jG(n-1,j)
       +\sum_{r=2}^n(-1)^r(r-1)\binom nr F_r(n).
\end{equation}
\textup{The first term counts the triples in posets with a unique minimal
point. The second counts those in posets with at least two.}
\end{proposition}
\begin{proof}
Suppose $x$ is the unique minimal point of $P$. From any other point,
descending in the order must eventually reach a minimal point, hence
$x$. Thus $x$ lies below every other point. Deleting $x$ leaves an
arbitrary poset $Q$ on the remaining $n-1$ points. Every nonempty
ideal of $P$ consists of $x$ together with an ideal of $Q$, and every
ideal of $Q$ extends in this way. In particular the empty ideal of
$Q$ gives $\{x\}$ in $P$. There is also the empty ideal of $P$.

If exactly $j$ entries of an ordered triple are nonempty, there
are $\binom3j$ ways to choose their positions. In each chosen
position we adjoin $x$ to one of the $d(Q)$ ideals of $Q$. These
choices are independent, so the same ideal may be used in several
positions. In Figure~\ref{fig:unique-minimum-ideals} the nonempty
entries occupy the second and third positions. Removing $x$ from
them gives the ideals $\varnothing$ and $\{a\}$ of $Q$. For
fixed $x$ and $Q$, summing over $j$ gives
\[
  \sum_{j=0}^3\binom3j d(Q)^j=(1+d(Q))^3 .
\]
For each $j$, the sum of $d(Q)^j$ over all orders on the remaining
points is $G(n-1,j)$. Multiplying by the $n$ choices for $x$ gives
the first term of~\eqref{eq:minima}. At $n=17$ this is
$17\bigl(G(16,0)+3G(16,1)+3G(16,2)+G(16,3)\bigr)$, using the
four known sixteen-point moments.

\begin{figure}[htbp]
\centering
\begin{tikzpicture}[x=1cm,y=1cm,>=stealth,
  point/.style={circle,draw,inner sep=2.1pt},
  relation/.style={->,shorten >=1pt,shorten <=1pt},
  heading/.style={font=\small\itshape},
  every label/.style={font=\scriptsize,label distance=1pt}]
  \node[heading,anchor=east] at (-1.15,0.55) {ideals of $P$};
  \node[heading,anchor=east] at (-1.15,-1.14) {ideals of $Q$};
  \foreach \col/\pos/\xfill/\afill/\ideal in
      {0/1/white/white/{\varnothing},
       3/2/black/white/{\{x\}},
       6/3/black/black/{\{x,a\}}} {
    \begin{scope}[shift={(\col,0)}]
      \node[heading] at (0.50,1.65) {position $\pos$};
      \node[point,fill=\xfill,label=left:$x$] (x) at (0,0) {};
      \node[point,fill=\afill,label=left:$a$] (a) at (0,0.55) {};
      \node[point,fill=white,label=left:$b$] (b) at (0,1.10) {};
      \draw[relation] (x) -- (a);
      \draw[relation] (a) -- (b);
      \node at (0.82,0.55) {$\ideal$};
    \end{scope}
  }
  \node[font=\scriptsize,align=center] at (0.5,-1.14) {no ideal chosen in $Q$};
  \foreach \col/\afill/\ideal in
      {3/white/{\varnothing},6/black/{\{a\}}} {
    \begin{scope}[shift={(\col,0)}]
      \draw[->,thick] (0.50,-0.13) -- (0.50,-0.67);
      \node[point,fill=\afill,label=left:$a$] (a) at (0,-1.42) {};
      \node[point,fill=white,label=left:$b$] (b) at (0,-0.87) {};
      \draw[relation] (a) -- (b);
      \node at (0.82,-1.14) {$\ideal$};
    \end{scope}
  }
\end{tikzpicture}
\caption{An ordered triple of ideals of the chain $x<a<b$. Filled dots
belong to the indicated ideal. The nonempty entries occupy positions
$2$ and $3$. Deleting the unique minimal point $x$ from these two
entries gives the ordered pair $(\varnothing,\{a\})$ of ideals of the
remaining chain $a<b$. The empty ideal in this pair comes from $\{x\}$
in position $2$.}
\label{fig:unique-minimum-ideals}
\end{figure}
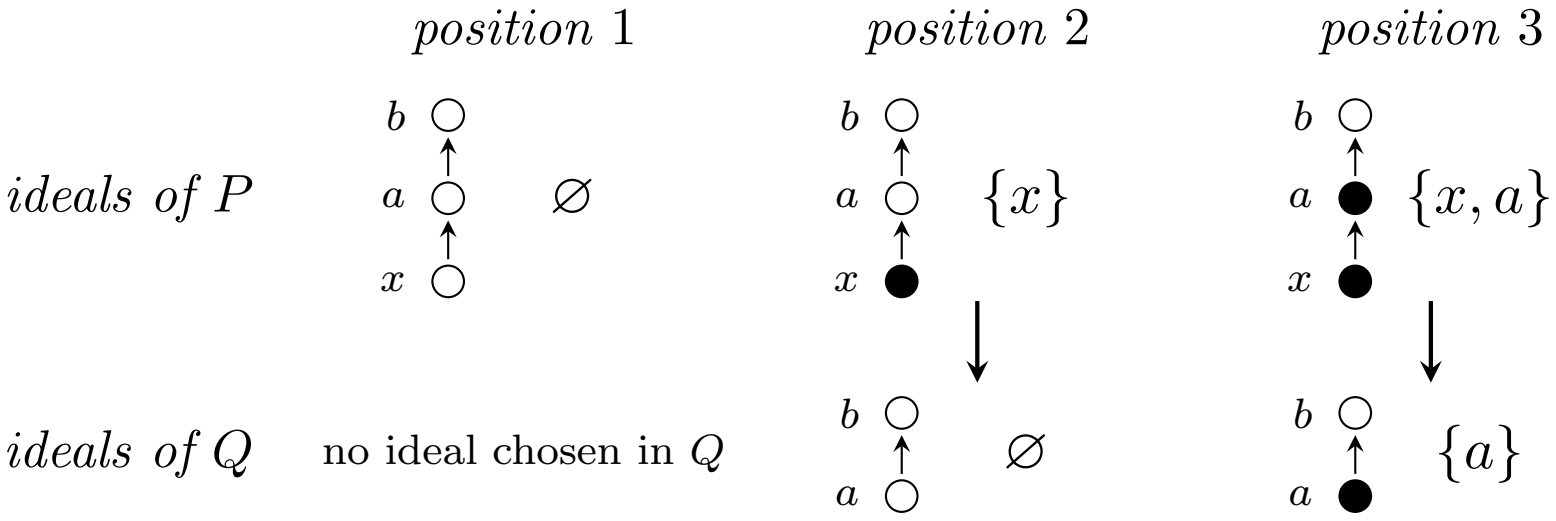

The sum in the second term of~\eqref{eq:minima} runs over the number
$r$ of points marked as minimal. For one prescribed set of $r$ points,
$F_r(n)$ counts the quadruples $(P,I_1,I_2,I_3)$ in which all those
points are minimal in $P$. Thus $\binom n2 F_2(n)$ adds the counts
for all pairs, $\binom n3 F_3(n)$ adds the counts for all sets of
three points, and so on up to $r=n$.

Now fix one poset $P$ with $k\ge2$ minimal points and one ordered
triple $(I_1,I_2,I_3)$ of its ideals. In $\binom nr F_r(n)$ this
quadruple is counted once for each way to mark $r$ of those $k$
minimal points. This gives $\binom kr$ occurrences when $r\le k$.
When $r>k$, the poset has too few minimal points to supply such a set.

Figure~\ref{fig:marked-minima} uses the ordered triple
$(I_1,I_2,I_3)=(\varnothing,\{1\},\{2\})$ in both posets.
The singletons are ideals in both because $1$ and $2$ are minimal
in each. The line headed ``one quadruple'' counts $(P,I_1,I_2,I_3)$
with weight $3-2=1$ for the upper poset ($k=3$) and $6-2\cdot4+3=1$
for the lower antichain ($k=4$). All $d(P)^3$ ordered triples of
ideals of $P$ admit the same markings, giving the second line of totals.

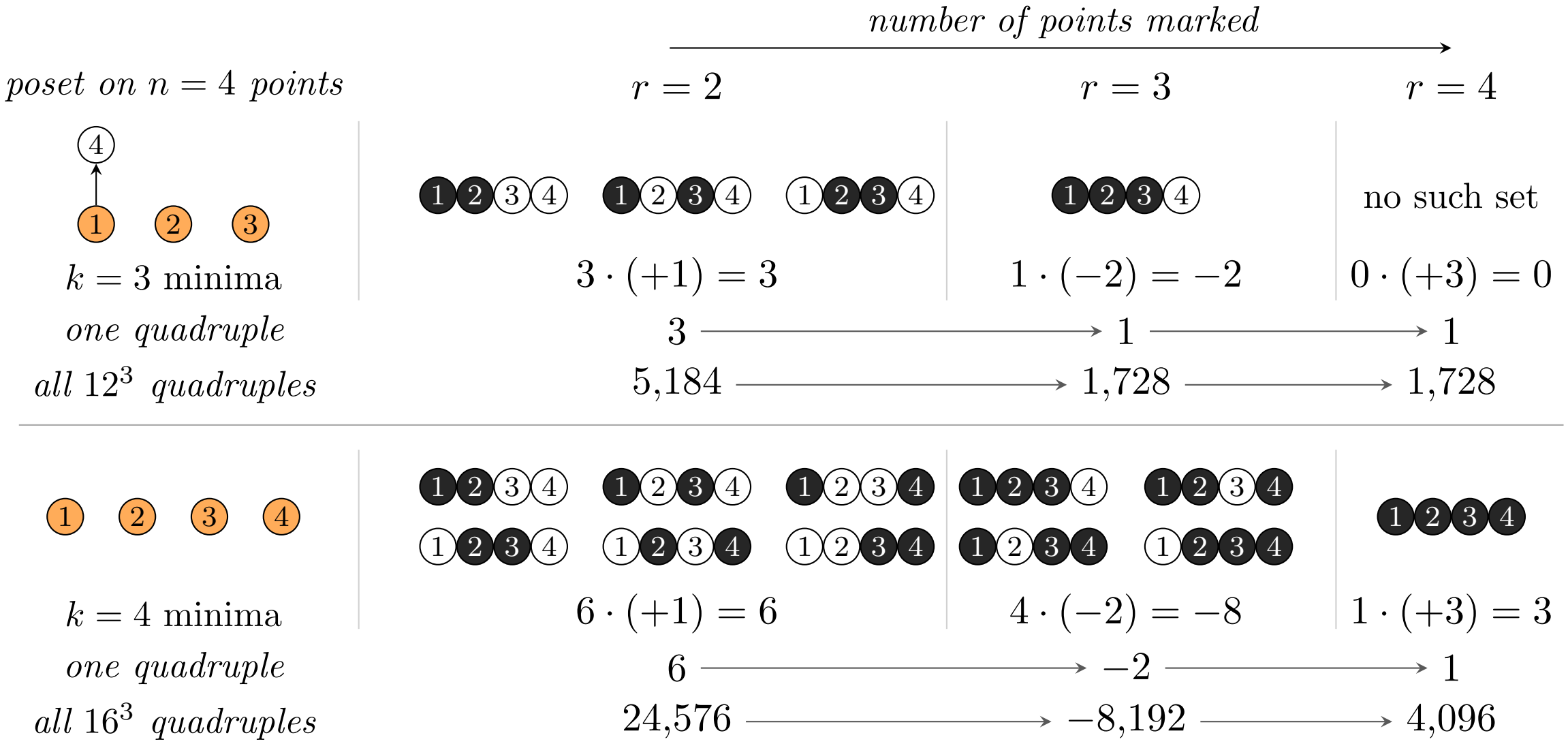
\begin{figure}[htbp]
\centering
\begin{tikzpicture}[x=1cm,y=1cm,>=stealth,
  point/.style={circle,draw=black,minimum size=10pt,inner sep=0pt,font=\scriptsize},
  minimum/.style={point,fill=orange!65},
  marked/.style={point,fill=black!85,text=white},
  unmarked/.style={point,fill=white},
  heading/.style={font=\small\itshape},
  marking/.pic={
    \foreach \flag [count=\i] in {#1}{
      \ifnum\flag=1
        \node[marked] at ({0.36*(\i-1)},0) {$\i$};
      \else
        \node[unmarked] at ({0.36*(\i-1)},0) {$\i$};
      \fi
    }
  }]
  \node[heading] at (1.15,2.10) {poset on $n=4$ points};
  \node[heading] at (9.78,2.72) {number of points marked};
  \draw[->,thin] (5.97,2.47) -- (13.56,2.47);
  \foreach \x/\r in {6.04/2,10.40/3,13.56/4}
    \node at (\x,2.10) {$r=\r$};
  \foreach \x in {2.95,8.66,12.44}{
    \draw[black!18,thin] (\x,1.76) -- (\x,0.02);
    \draw[black!18,thin] (\x,-1.43) -- (\x,-3.17);
  }

  \foreach \x/\i in {0.40/1,1.15/2,1.90/3}
    \node[minimum] (lower\i) at (\x,0.76) {$\i$};
  \node[unmarked] (upper) at (0.40,1.53) {$4$};
  \draw[->] (lower1) -- (upper);
  \node[font=\small] at (1.15,0.25) {$k=3$ minima};

  \pic at (3.72,1.04) {marking={1,1,0,0}};
  \pic at (5.50,1.04) {marking={1,0,1,0}};
  \pic at (7.28,1.04) {marking={0,1,1,0}};
  \pic at (9.86,1.04) {marking={1,1,1,0}};
  \node[font=\small] at (13.56,1.04) {no such set};
  \node at (6.04,0.25) {$3\cdot(+1)=3$};
  \node at (10.40,0.25) {$1\cdot(-2)=-2$};
  \node at (13.56,0.25) {$0\cdot(+3)=0$};

  \draw[black!35] (-0.35,-1.19) -- (14.65,-1.19);

  \begin{scope}[yshift=-1.08cm]
  \foreach \x/\i in {0.10/1,0.80/2,1.50/3,2.20/4}
    \node[minimum] at (\x,-1.00) {$\i$};
  \node[font=\small] at (1.15,-1.94) {$k=4$ minima};

  \pic at (3.72,-0.71) {marking={1,1,0,0}};
  \pic at (5.50,-0.71) {marking={1,0,1,0}};
  \pic at (7.28,-0.71) {marking={1,0,0,1}};
  \pic at (3.72,-1.29) {marking={0,1,1,0}};
  \pic at (5.50,-1.29) {marking={0,1,0,1}};
  \pic at (7.28,-1.29) {marking={0,0,1,1}};
  \pic at (8.96,-0.71) {marking={1,1,1,0}};
  \pic at (10.76,-0.71) {marking={1,1,0,1}};
  \pic at (8.96,-1.29) {marking={1,0,1,1}};
  \pic at (10.76,-1.29) {marking={0,1,1,1}};
  \pic at (13.02,-1.00) {marking={1,1,1,1}};
  \node at (6.04,-1.94) {$6\cdot(+1)=6$};
  \node at (10.40,-1.94) {$4\cdot(-2)=-8$};
  \node at (13.56,-1.94) {$1\cdot(+3)=3$};
  \end{scope}

  \foreach \level/\rowheading/\pairs/\afterthree/\afterfour in {
    -0.28/{one quadruple}/3/1/1,
    -0.80/{all $12^3$ quadruples}/{5{,}184}/{1{,}728}/{1{,}728},
    -3.55/{one quadruple}/6/-2/1,
    -4.07/{all $16^3$ quadruples}/{24{,}576}/{-8{,}192}/{4{,}096}}{
    \node[heading] at (1.15,\level) {\rowheading};
    \node (afterpairs) at (6.04,\level) {$\pairs$};
    \node (aftertriples) at (10.40,\level) {$\afterthree$};
    \node (afterfour) at (13.56,\level) {$\afterfour$};
    \draw[->,thin,black!65] (afterpairs) -- (aftertriples);
    \draw[->,thin,black!65] (aftertriples) -- (afterfour);
  }
\end{tikzpicture}
\caption{Counting quadruples $(P,I_1,I_2,I_3)$ for two posets on
$n=4$ points. Orange points are the $k$ minimal points of the poset
$P$ at the left. Black circles show which $r$ of them are marked.
Beneath each group, the number of markings is multiplied by its
inclusion--exclusion coefficient. The first line of arrows gives the
running total for one quadruple, with ideals $(\varnothing,\{1\},\{2\})$.
The second multiplies each total by the number of ordered triples
of ideals of the same poset. In the
upper poset each triple is counted by three pairs and by one set
of three, so subtracting twice leaves one copy of each of its
$12^3$ triples. Figure~\ref{fig:core-count} shows where these triples
enter the computation from smaller posets.}
\label{fig:marked-minima}
\end{figure}

In general the multiplier $w_r$ of $\binom nr F_r(n)$ must satisfy
\[
 \sum_{r=2}^{k} w_r\binom kr=1 \qquad (2\le k\le n).
\]
These equations determine the multipliers in succession, since the
coefficient of $w_k$ in the equation for $k$ is $\binom kk=1$.
The examples gave $1,-2,3$ for $r=2,3,4$.

The first three multipliers suggest $w_r=(-1)^r(r-1)$. The sum we
want to evaluate starts at $r=2$, since the second term
of~\eqref{eq:minima} begins with marked pairs. Our goal is to show
that this sum equals $1$ for every $k\ge2$. To use the full binomial
expansion, we first extend the sum to $r=0$. Substituting $r=0$ and
$r=1$ into $(-1)^r(r-1)\binom kr$ gives $-1$ and $0$, respectively.
Thus the two sums are related by
\[
 \underbrace{\sum_{r=0}^k(-1)^r(r-1)\binom kr}_{\text{extended sum}}
 =\underbrace{(-1)}_{r=0}+\underbrace{0}_{r=1}
  +\underbrace{\sum_{r=2}^k(-1)^r(r-1)\binom kr}_{\text{original sum}} .
\]
For example, when $k=4$ the original sum is $6-8+3=1$ and the
extended sum is $-1+0+6-8+3=0$. For every $k\ge2$ the extended
sum is one less than the original. Proving that the extended sum is
zero therefore shows that the original sum is $1$, which means that
the second term of~\eqref{eq:minima} counts the chosen poset and
ordered triple of its ideals exactly once.

We now split the factor $r-1$ in the extended sum. Both sums on the
right still start at $r=0$.
\[
 \sum_{r=0}^k(-1)^r(r-1)\binom kr
 =\sum_{r=0}^k(-1)^r r\binom kr-\sum_{r=0}^k(-1)^r\binom kr .
\]
For the sum without the factor $r$, the binomial theorem gives
$\sum_{r=0}^k\binom kr x^r=(1+x)^k$. Taking $x=-1$ gives exactly
the alternating signs in that sum, so its value is $(1-1)^k=0$.

For the sum with the factor $r$, consider first $k=4$. The term for
$r=0$ vanishes. Among four points there are four singletons, six
pairs, four sets of three and one set of four. Their respective
factors $(-1)^r r$ are $-1,+2,-3,+4$. Thus the sum is
\[
 (-1)\cdot4+(+2)\cdot6+(-3)\cdot4+(+4)\cdot1
 =-4+12-12+4 .
\]
Each term is a multiple of $-4$. For example, the six pairs contribute
$+12$, which is $(-4)(-3)$. Taking out $-4$ from all four terms gives
\[
 -4+12-12+4=-4(1-3+3-1).
\]
To identify the expression in parentheses, expand
$(1+x)^3=1+3x+3x^2+x^3$. At $x=-1$ the right side becomes
$1-3+3-1$, so the four-point sum equals $-4(1-1)^3=0$.

In the four-point example the equality
$12=(-4)\bigl(12/(-4)\bigr)=(-4)(-3)$ shows both steps. The division gives the
number inside the parentheses, and the factor outside multiplies it
back to $12$. For $k$ minimal points, multiplying and dividing the
original term by the same nonzero number $-k$ gives
\[
 (-1)^r r\binom kr
 =(-k)\left(\frac{(-1)^r r\binom kr}{-k}\right)
 =(-k)\left((-1)^{r-1}\frac{r\binom kr}{k}\right).
\]
For $1\le r\le k$, the identities $k!=k(k-1)!$ and $r!=r(r-1)!$
give the following value for the unsigned part of the quotient.
\[
 \frac{r\binom kr}{k}
 =\frac{r\,k!}{k\,r!\,(k-r)!}
 =\frac{(k-1)!}{(r-1)!\,(k-r)!}
 =\binom{k-1}{r-1}.
\]
The factor $-k$ is the same for every term, so we can take it outside
the sum. The $r=0$ term is zero. For the remaining terms the index
$r-1$ runs from $0$ to $k-1$, giving
\[
 \sum_{r=0}^k(-1)^r r\binom kr
 =(-k)\sum_{r=1}^k(-1)^{r-1}\binom{k-1}{r-1}
 =(-k)(1-1)^{k-1}=0 \qquad (k\ge2).
\]

The extended sum is therefore $0-0=0$. Returning to the original
range $2\le r\le k$ removes the two extra terms and gives
$0-(-1)-0=1$. Thus the chosen quadruple is counted once.
\end{proof}

On four points the entire calculation can be carried out by hand.
The second term of~\eqref{eq:minima} needs $F_2(4)$, $F_3(4)$ and
$F_4(4)$. For $F_2(4)$ the marked points are $1,2$ and the core is
an order on $\{3,4\}$. There are two shapes. For the chain $3<4$,
placing $1$ below $3$ also places it below $4$. Thus the set above
$1$ can be $\varnothing$, $\{4\}$ or $\{3,4\}$,
and the same three choices are available independently for $2$.
The left grid of Figure~\ref{fig:core-count} gives one extension
per cell, with the set above $1$ at the left of its row and the set
above $2$ at the top of its column. The right grid does the same
for the antichain core. There all four subsets of $\{3,4\}$ are
available, giving sixteen extensions.

Each cell contains the number of ideals of the extended poset $P$.
For example, in both grids the row $\{4\}$ and the column
$\varnothing$ place $1$ below $4$ and leave $2$ isolated. In the
chain core $3$ was already below $4$. An ideal of the extension
that contains $4$ must therefore contain both $1$ and $3$. If $4$
is omitted, any subset of $\{1,3\}$ is possible. The isolated point
$2$ is optional in all five cases, giving $(1+4)\cdot2=10$ ideals.
Starting from the antichain gives an extension whose only strict
comparison is $1<4$.
The choices for this pair are $\varnothing$, $\{1\}$ and $\{1,4\}$.
Points $2$ and $3$ are both isolated, giving $3\cdot2\cdot2=12$
ideals. These two cells therefore contribute $10^3$ and $12^3$
ordered triples of ideals, respectively. For a fixed core $Q$, adding
$d(P)^3$ over all cells of its grid gives $H_2(Q)$. The nine cells
for the chain $3<4$ give $6{,}383$, and the sixteen cells for the
antichain give $18{,}857$.

\begin{figure}[htbp]
\centering
\begin{tikzpicture}[x=1cm,y=1cm,>=stealth,
  point/.style={circle,draw,minimum size=12pt,inner sep=0pt,font=\scriptsize},
  minimum/.style={point,fill=orange!65},
  heading/.style={font=\small\itshape},
  counts/.style={font=\small,inner sep=0pt},
  endpoint/.style={font=\small,align=center}]
  \begin{scope}[yshift=0.88cm]
  \node[heading] at (1.34,5.25) {chain cores};
  \node[minimum] (lowfour) at (0.64,3.87) {$4$};
  \node[point] (highthree) at (0.64,4.67) {$3$};
  \draw[->] (lowfour) -- (highthree);
  \node[minimum] (lowthree) at (2.04,3.87) {$3$};
  \node[point] (highfour) at (2.04,4.67) {$4$};
  \draw[->] (lowthree) -- (highfour);
  \node[endpoint] at (0.64,3.37) {$4<3$};
  \node[endpoint] at (2.04,3.37) {$3<4$};
  \draw[->] (2.42,4.27) -- node[above,font=\scriptsize] {put $1$ below $4$}
    node[below,font=\scriptsize] {leave $2$ isolated} (4.94,4.27);
  \node[heading] at (5.99,5.25) {one extension};
  \node[minimum] (chainone) at (5.26,3.87) {$1$};
  \node[minimum] (chainthree) at (6.00,3.87) {$3$};
  \node[minimum] at (6.80,3.87) {$2$};
  \node[point] (chainfour) at (5.63,4.67) {$4$};
  \draw[->] (chainone) -- (chainfour);
  \draw[->] (chainthree) -- (chainfour);
  \draw[black!35] (7.22,5.45) -- (7.22,3.27);

  \node[heading] at (8.55,5.25) {antichain core};
  \node[minimum] at (8.21,4.27) {$3$};
  \node[minimum] at (8.89,4.27) {$4$};
  \draw[->] (9.25,4.27) -- node[above,font=\scriptsize] {put $1$ below $4$}
    node[below,font=\scriptsize] {leave $2$ isolated} (11.78,4.27);
  \node[heading] at (13.03,5.25) {one extension};
  \node[minimum] (one) at (12.38,3.87) {$1$};
  \node[minimum] at (13.03,3.87) {$2$};
  \node[minimum] at (13.68,3.87) {$3$};
  \node[point] (four) at (12.38,4.67) {$4$};
  \draw[->] (one) -- (four);
  \end{scope}

  \node[endpoint] at (3.55,3.26)
    {An ideal containing $4$ must contain $1$ and $3$.\\
     If it omits $4$, it may contain any subset of $\{1,3\}$.\\
     In either case it may include or omit $2$.};
  \node[endpoint] at (11.18,3.26)
    {If an ideal omits $4$, it may include or omit $1$.\\
     If it contains $4$, it must also contain $1$.\\
     In either case, $2$ and $3$ are independently optional.};
  \node[endpoint] at (3.55,2.43) {$d(P)=(1+4)\cdot2=10,\quad d(P)^3=1{,}000$};
  \node[endpoint] at (11.18,2.43) {$d(P)=3\cdot2\cdot2=12,\quad d(P)^3=1{,}728$};

  \node[endpoint] at (7.37,1.80)
    {Each cell gives the number of ideals $d(P)$ of the extension $P$ specified by its row and column.};
  \node[heading] at (3.55,1.20) {grid for $3<4$};
  \node[heading] at (11.18,1.20) {grid for the antichain};
  \node[counts] at (3.55,-0.44) {%
    \renewcommand{\arraystretch}{1.12}\setlength{\tabcolsep}{4pt}%
    \begin{tabular}{c|ccc}
      & \multicolumn{3}{c}{\scriptsize points above $2$}\\
      \scriptsize points above $1$ & $\varnothing$ & $\{4\}$ & $\{3,4\}$\\
      \hline
      $\varnothing$ & 12 & 10 & 8\\
      $\{4\}$       & \textbf{10} &  9 & 7\\
      $\{3,4\}$     &  8 &  7 & 6
    \end{tabular}};
  \node[counts] at (11.18,-0.44) {%
    \renewcommand{\arraystretch}{1.12}\setlength{\tabcolsep}{4pt}%
    \begin{tabular}{c|cccc}
      & \multicolumn{4}{c}{\scriptsize points above $2$}\\
      \scriptsize points above $1$ & $\varnothing$ & $\{3\}$ & $\{4\}$ & $\{3,4\}$\\
      \hline
      $\varnothing$ & \textbf{16} & 12 & 12 & 10\\
      $\{3\}$       & 12 & 10 & 9 & 8\\
      $\{4\}$       & \textbf{12} & 9 & 10 & 8\\
      $\{3,4\}$     & 10 & 8 & 8 & 7
    \end{tabular}};
  \node[endpoint] at (3.55,-2.09) {$H_2(Q)=$ sum of the nine cubes $=6{,}383$};
  \node[endpoint] at (11.18,-2.09) {$H_2(Q)=$ sum of the sixteen cubes $=18{,}857$};

  \draw[black!35] (0.23,-2.42) -- (14.50,-2.42);
  \node[endpoint] at (7.37,-3.00)
    {On labels $3,4$ there are two chains ($3<4$ and $4<3$) and one antichain. By~\eqref{eq:core},\\[2pt]
     $F_2(4)=2\cdot6{,}383+1\cdot18{,}857=31{,}623$.};
  \draw[black!35] (0.23,-3.58) -- (14.50,-3.58);
  \node[endpoint,anchor=west] at (0.43,-4.06) {one-point core $\{4\}$};
  \node[endpoint,anchor=west] at (5.17,-4.06)
     {$F_3(4)=16^3+3\cdot12^3+3\cdot10^3+9^3=13{,}009$};
  \node[endpoint,anchor=west] at (0.43,-4.63) {empty core};
  \node[endpoint,anchor=west] at (5.17,-4.63) {$F_4(4)=16^3=4{,}096$};
  \node[endpoint] at (7.37,-5.41)
     {quadruples in posets with at least two minima\\[2pt]$6F_2(4)-8F_3(4)+3F_4(4)=97{,}954$ by~\eqref{eq:minima}};
\end{tikzpicture}
\caption{Computing $F_2(4)$, $F_3(4)$ and $F_4(4)$ from their cores.
For $F_2(4)$ the points $1,2$ must be minimal. Each grid starts from
one core $Q$. Its row headings list the points above $1$ and its column
headings list the points above $2$. Together a row and a column
determine one extended poset $P$ on four points. The entry in their
cell is $d(P)$, the number of ideals of that poset. In each grid the
row $\{4\}$ and column $\varnothing$ give the extension drawn above it.
These entries are $10$ and $12$, respectively. The bold $16$ counts the
ideals of the four-point antichain, where every subset is an ideal.
Cubing each entry counts the ordered triples of ideals of its extension.
Adding these cubes over one grid gives $H_2(Q)$. Swapping $3$ and $4$
gives the other labeled chain with the same total of $6{,}383$.}
\label{fig:core-count}
\end{figure}

To obtain $F_2(4)$, we keep $1$ and $2$ fixed as minimal points and
add $H_2(Q)$ once for each order $Q$ on $\{3,4\}$, as
in~\eqref{eq:core}. Every poset counted by $F_2(4)$ belongs to
exactly one of these sums, since deleting $1$ and $2$ recovers its
core. There are two distinct chains, $3<4$ and $4<3$. Exchanging
$3$ and $4$ carries every extension and its triples of ideals from
one chain to the other, so both give $6{,}383$. There is just one
order in which $3$ and $4$ are incomparable. Thus
\[
 F_2(4)=\underbrace{6{,}383}_{3<4}
       +\underbrace{6{,}383}_{4<3}
       +\underbrace{18{,}857}_{\text{antichain}}
       =31{,}623 .
\]

\begin{samepage}
For $F_3(4)$ the marked points are $1,2,3$ and the core consists of
the single point $4$. The only possible strict comparisons are
$1<4$, $2<4$ and $3<4$. Each can be present or absent, giving eight
posets.\par
\end{samepage}
In all eight, an ideal omitting $4$ can be any subset of
$\{1,2,3\}$. An ideal containing $4$ must also contain the points
below it. If there are $0,1,2,3$ such points, respectively, this
leaves $8,4,2,1$ choices for an ideal containing $4$. Adding the
eight ideals omitting $4$ gives $16,12,10,9$ ideals. There are
$1,3,3,1$ ways to choose which points lie below $4$, so
\[
 F_3(4)=16^3+3\cdot12^3+3\cdot10^3+9^3=13{,}009 .
\]
The first summand comes from the antichain, in which none of the
three comparisons is present. If all four points are marked, the
antichain is the only possible poset. Its $16^3=4{,}096$ ordered
triples are therefore one contribution to $F_3(4)$ and the whole
of $F_4(4)$.

There are six pairs of points, four sets of three and one set of
four. Applying the multipliers $1,-2,3$ from~\eqref{eq:minima}
gives the number of quadruples in posets with at least two minimal
points,
\[
 6\cdot31{,}623-2\cdot4\cdot13{,}009+3\cdot4{,}096=97{,}954 .
\]
For a unique minimal point there are four choices for the point.
Of the orders on the remaining three points, six have four ideals,
six have five, six have six and one has eight. Adjoining the
minimum increases each ideal count by one, so these posets give
$4(6\cdot5^3+6\cdot6^3+6\cdot7^3+9^3)=19{,}332$ quadruples.
Together the two terms give $G(4,3)=117{,}286$, in agreement
with a direct sum of $d(P)^3$ over the $219$ labeled four-point
posets.

For $G(17,3)$ the same construction gives the sixteen entries
of Table~\ref{tab:marked}, each from cores of one size. For
example, the two shapes in Figure~\ref{fig:core-count} occur
at $r=15$, when only $16$ and $17$ remain in the core. The
weights are again two and one, but this time fifteen marked points
are attached, giving $F_{15}(17)=2H_{15}(\text{chain})+
H_{15}(\text{antichain})$. At each core size we add the weighted
contributions in disjoint groups and combine the group totals, as
described in Section~\ref{sec:computation}. Only then do we apply
the coefficients in~\eqref{eq:minima}. The pair count has coefficient
$136$, the count for three specified points has coefficient
$-2\binom{17}{3}=-1{,}360$, and the last count has coefficient $-16$.
Adding the unique-minimum term from the known sixteen-point moments
gives $G(17,3)$ and hence $P(20)$ by~\eqref{eq:affine}.

The largest cores occur in $F_2(17)$, with $1,2$ marked and fifteen
points remaining. For these cores a grid like those in
Figure~\ref{fig:core-count} would require one cell for every pair of
upsets. The next section groups the triples of ideals so that $H_2(Q)$
can be computed by a sweep over the ideals of one core at a time.

\subsection{Two specified minima and the fifteen-point sweep}\label{sec:two}

The largest cores occur in $F_2(17)$. For each fifteen-point core $Q$
we must count the ways to adjoin two minimal points $x,y$ and choose
an ordered triple of ideals of the extended poset. This is $H_2(Q)$.
Once it is known for each core, \eqref{eq:core} gives $F_2(17)$.

\begin{figure}[htbp]
\centering
\begin{tikzpicture}[x=1cm,y=1cm,>=stealth,
  pt/.style={circle,fill=black,inner sep=1.7pt},
  mn/.style={circle,draw=black,fill=orange!80,inner sep=2.2pt},
  rel/.style={->,thick,shorten >=1pt,shorten <=1pt},
  every label/.style={font=\scriptsize}, note/.style={font=\scriptsize},
  value/.style={font=\small,blue!50!black}]
  \foreach \x/\leftedge/\rightedge/\count/\xideal/\yideal in
      {0/0/0/8/{\{c\}}/{\{c\}},
       3.0/1/0/6/{\varnothing}/{\{c\}},
       6.0/0/1/6/{\{c\}}/{\varnothing},
       9.0/1/1/5/{\varnothing}/{\varnothing}} {
    \begin{scope}[shift={(\x,0)}]
      \node[pt,label=above:$c$] (c) at (0,1.17) {};
      \node[mn,label=below:$x$] (x) at (-0.57,0) {};
      \node[mn,label=below:$y$] (y) at (0.57,0) {};
      \ifnum\leftedge=1 \draw[rel] (x)--(c); \fi
      \ifnum\rightedge=1 \draw[rel] (y)--(c); \fi
      \node[note] at (0,-0.65) {$A_x=\xideal$};
      \node[note] at (0,-1.00) {$A_y=\yideal$};
      \node[value] at (0,-1.45) {$W=\count$};
    \end{scope}
  }
\end{tikzpicture}
\caption{All ways to attach two specified minimal points $x,y$ to the
one-point core $Q=\{c\}$. The core point $c$ belongs to $A_x$ when
it is incomparable with $x$, and to $A_y$ when it is incomparable
with $y$. Each value of $W$ gives the number of ideals in the poset
above it. In the second drawing, each of the three ideals of the
chain $x<c$ can be taken with or without $y$, giving $3\cdot2=6$
ideals. The four posets therefore contribute
$H_2(Q)=8^3+6^3+6^3+5^3=1069$ ordered triples of ideals.}
\label{fig:two-minima}
\end{figure}
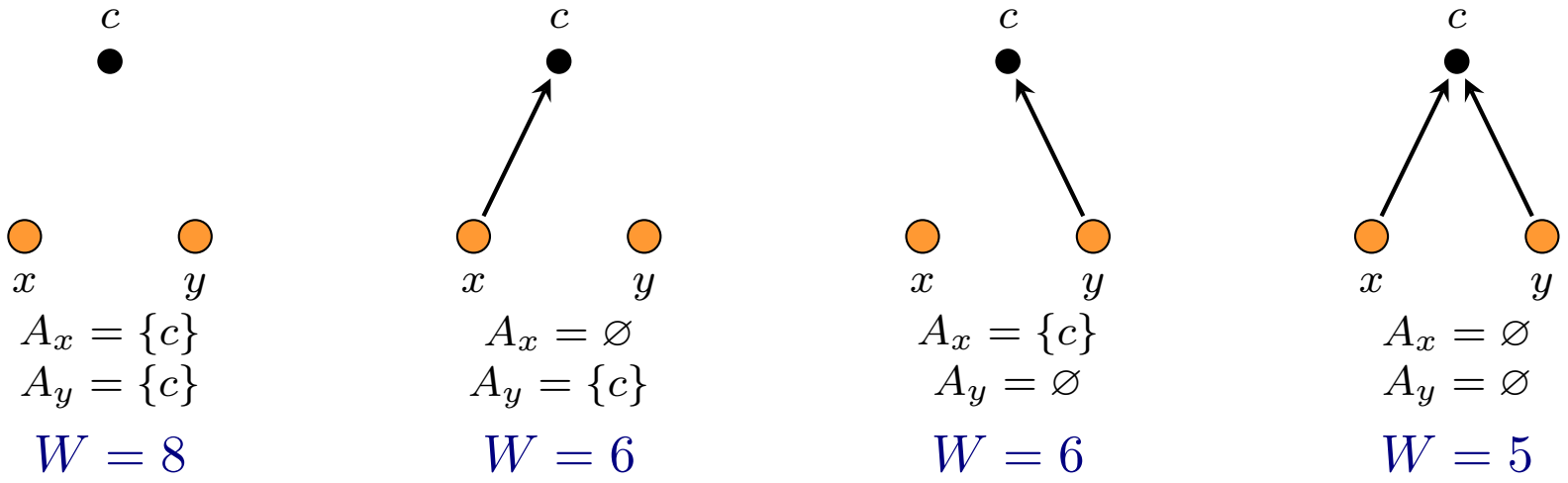

Each core point is either above $x$ or incomparable with $x$, since
$x$ is minimal. Write $A_x$ for the set of core points incomparable
with $x$. If $q\in A_x$ and $p<q$ in the core, then $p$ also belongs
to $A_x$, since $x<p$ would imply $x<q$. Thus $A_x$ is an ideal of
$Q$. Conversely, any core ideal can serve as $A_x$. We place $x$
below every point outside it and leave $x$ incomparable with every
point in it. An independent choice of
$A_y$ does the same for $y$, and $x$ and $y$ are incomparable. For
example, in the second drawing of Figure~\ref{fig:two-minima} the core
has just one point $c$. Here $x<c$ and $y$ is incomparable with $c$,
so $A_x=\varnothing$ and $A_y=\{c\}$.

With these two attachments fixed, an ideal $E$ of the extended poset
is determined by which of $x,y$ it contains and which core points it
contains. The latter form an ideal $E\cap Q$ of the core, called the
\emph{trace} of $E$. Write $d=|\J(Q)|$ for the number of core ideals and
$s(I)$ for the number of core ideals contained in a core ideal $I$.
In particular, $s(\varnothing)=1$, since the empty ideal is one choice.

If $E$ contains both $x$ and $y$, any of the $d$ core ideals can be
its trace. If $E$ contains $y$ and omits $x$, it must omit every point above $x$.
Its trace can then be any ideal contained in $A_x$, giving $s(A_x)$
choices. An ideal containing $x$ and omitting $y$ has $s(A_y)$ possible traces. If $E$ omits
both points, its trace must lie in $A_x\cap A_y$, giving
$s(A_x\cap A_y)$ choices. Adding the four cases gives the number
$W(A_x,A_y)$ of ideals of this extension. Each of the three entries of
the ordered triple can be chosen independently from these same ideals.
Thus
\begin{equation}\label{eq:two}
 W(A_x,A_y)=d+s(A_x)+s(A_y)+s(A_x\cap A_y),\qquad
 H_2(Q)=\sum_{A_x,A_y\in\J(Q)}W(A_x,A_y)^3 .
\end{equation}
Each grid in Figure~\ref{fig:core-count} fixes the core $Q$, so $d=3$
throughout the grid for the chain $3<4$ and $d=4$ throughout the
antichain grid. Each cell gives $W$ for one way of attaching $x=1$
and $y=2$ to that core. The extension drawn above each grid corresponds
to the cell in row $\{4\}$ and column $\varnothing$. The row puts only $4$
above $1$, and the column puts no point above $2$, so $A_x=\{3\}$
and $A_y=\{3,4\}$ in these two cells. Formula~\eqref{eq:two} gives
the bold entry $W=3+2+3+2=10$ in the chain grid and the bold entry
$W=4+2+4+2=12$ in the antichain grid.

On the one-point core $Q=\{c\}$, the second drawing therefore gives
$W=2+1+2+1=6$. Over the four drawings the numbers of ideals are
$8,6,6,5$. This is the only core on the remaining point when two
points of a three-point poset are specified as minimal, so
$F_2(3)=H_2(\{c\})=8^3+2\cdot6^3+5^3=1069$. When all three points
must be minimal, only the antichain qualifies and $F_3(3)=8^3=512$.
For each pair, $1069-512=557$ triples belong to posets with exactly
that pair minimal. Including the antichain gives $3\cdot557+512=2183$
triples in posets with at least two minimal points.

There are three choices for a unique minimal point. Deleting it leaves
the two-point antichain or one of the two labeled chains. The antichain
has four ideals and each chain has three, so putting the minimal point
back gives five or four ideals, respectively. Proposition~\ref{prop:minima}
on three points now reads
\begin{equation}\label{eq:threecheck}
 G(3,3)=3(5^3+2\cdot4^3)+3\cdot1069-2\cdot512=2942 .
\end{equation}
The nineteen labeled three-point posets have $4,5,6,8$ ideals with
respective multiplicities $6,6,6,1$. Weighting each cube by its
multiplicity also gives $2942$.

On a fifteen-point core the difficulty is the number of attachments.
For the antichain, for example, each subset is an ideal, so $d=2^{15}$
and the sum in~\eqref{eq:two} has $d^2=2^{30}$ ordered pairs.
To group triples across attachments, take a quadruple $(P,I_1,I_2,I_3)$
and let $U$ be the union of those $I_j$ that contain neither marked
point. If all three ideals contain a marked point, set $U=\varnothing$.
Each ideal in the union lies entirely in $Q$ and is downward closed,
so $U$ is a core ideal. If a marked point lay below a point of $U$,
the ideal contributing that point would also contain the marked point.
Thus both $A_x$ and $A_y$ must contain $U$.
Figure~\ref{fig:core-ideal-union} shows this grouping for the same
two labeled cores whose grids appear in Figure~\ref{fig:core-count}.

\begin{figure}[htbp]
\centering
{\small
In the extension whose only strict comparison is $1<4$, take the ordered triple
\[
 \bigl(\underbrace{\{1,4\}}_{\text{contains }1},\quad
       \underbrace{\{3\}}_{\text{omits both}},\quad
       \underbrace{\{2\}}_{\text{contains }2}\bigr)
 \qquad\Longrightarrow\qquad U=\{3\}.
\]
This quadruple contributes one to the antichain row under $U=\{3\}$.
\par\medskip
\begin{tabular}{lrrrrr}
 \toprule
 Core $Q$ & $U=\varnothing$ & $U=\{3\}$ & $U=\{4\}$ & $U=\{3,4\}$ & Total $H_2(Q)$\\
 \midrule
 Chain $3<4$ & $4{,}896$ & $1{,}090$ & $0$ & $397$ & $6{,}383$\\
 Antichain on $\{3,4\}$ & $14{,}828$ & $1{,}612$ & $1{,}612$ & $805$ & $18{,}857$\\
 \bottomrule
\end{tabular}\par}
\caption{Grouping the quadruples $(P,I_1,I_2,I_3)$ of
Figure~\ref{fig:core-count} by the union $U$ of the ideals that omit
both marked points $1,2$. Each row counts all extensions of one labeled
core. For the chain $3<4$, a core ideal containing $4$ also contains $3$.
This explains the zero under $\{4\}$ and shows that $U=\{3,4\}$
requires at least one entry equal to $\{3,4\}$. That set is an ideal of
$P$ only when both marked points are isolated, the upper-left cell of
the chain grid in Figure~\ref{fig:core-count}. Of its $12^3$ triples,
$11^3$ avoid this ideal, leaving $12^3-11^3=397$ in this column.}
\label{fig:core-ideal-union}
\end{figure}

To see how the grouping helps evaluate~\eqref{eq:two}, consider the
term $3d\,s(A_x\cap A_y)^2$ in the expansion of the cube. This term counts
triples in which one entry contains both new points and the other two
omit both. The entry containing both can occupy any of the three positions
and has $d$ possible traces. The two remaining traces must both lie in
$A_x\cap A_y$.

Here $U$ is the union of those two traces. Once $U$ is known, each
attachment ideal can be any core ideal containing $U$.
Figure~\ref{fig:meet-sum} illustrates this on the two-point
antichain $\{a,b\}$. Exactly three ordered pairs of traces have union
$\{a\}$, namely $(\varnothing,\{a\})$, $(\{a\},\varnothing)$ and
$(\{a\},\{a\})$. Each of $A_x$ and $A_y$ can then be $\{a\}$ or
$\{a,b\}$. Thus this union accounts for $3\cdot2\cdot2=12$ choices
in the sum of $s(A_x\cap A_y)^2$ over all attachments. With three choices
for the position of the remaining entry and four choices for its
trace, these $12$ choices account for $3\cdot4\cdot12=144$ of the
$1{,}612$ quadruples in the antichain row under $U=\{3\}$ in
Figure~\ref{fig:core-ideal-union},
with $a=3$ and $b=4$.

\begin{figure}[htbp]
\centering
\newcommand{\unionentry}[1]{\textcolor{blue!55!black}{\textbf{#1}}}
\begin{tikzpicture}[x=1cm,y=1cm,>=stealth,
    head/.style={font=\scriptsize\itshape},
    datum/.style={font=\small,inner sep=0pt}]
  \node[head] at (0,1.50) {by attachments $(A_x,A_y)$};
  \node[datum] at (0,0) {%
    \begin{tabular}{c|rrrr}
      $A_x\backslash A_y$ & $\varnothing$ & $\{a\}$ & $\{b\}$ & $\{a,b\}$\\
      \hline
      $\varnothing$ & 1 & 1 & 1 & 1\\
      $\{a\}$       & 1 & \unionentry{4} & 1 & \unionentry{4}\\
      $\{b\}$       & 1 & 1 & 4 & 4\\
      $\{a,b\}$     & 1 & \unionentry{4} & 4 & \unionentry{16}
    \end{tabular}};
  \draw[->,thick] (2.78,0)--(3.73,0);
  \node[head] at (7.35,1.50) {by union $U$ of the two chosen ideals};
  \node[datum] at (7.35,0) {%
    \begin{tabular}{c|rrr}
      $U$ & $v_2(U)$ & $u_0(U)$ & $v_2(U)u_0(U)^2$\\
      \hline
      $\varnothing$ & 1 & 4 & 16\\
      $\{a\}$       & 3 & 2 & \unionentry{12}\\
      $\{b\}$       & 3 & 2 & 12\\
      $\{a,b\}$     & 9 & 1 & 9
    \end{tabular}};
  \node[font=\small] at (0,-1.53) {$4+10+10+25=49$};
  \node[font=\small] at (7.35,-1.53) {$16+12+12+9=49$};
\end{tikzpicture}
\caption{Two evaluations of $\sum_{A_x,A_y}s(A_x\cap A_y)^2$ for the
two-point antichain $Q=\{a,b\}$. Each entry on the left counts the ordered
pairs of core ideals contained in $A_x\cap A_y$. On the right, $v_2(U)$
counts the pairs whose union is exactly $U$, and $u_0(U)$ counts the
core ideals containing $U$. The four bold entries on the left are the
choices of $(A_x,A_y)$ allowing union $\{a\}$. Each includes three
pairs of traces with that union, giving the bold contribution of $12$
on the right.}
\label{fig:meet-sum}
\end{figure}

For the general term, we prescribe which of $x,y$ belong to each entry
of the triple. Suppose $i$ entries contain $y$ and omit $x$, $j$ contain $x$
and omit $y$, and $h$ omit both. Each of the other $3-i-j-h$ entries
contains both points and can have any of the $d$ traces. The $h$ entries
omitting both points are precisely those whose traces form $U$ by union.
Write $v_h(U)$ for the number of ordered lists of $h$ core ideals whose
union is exactly $U$. When $h=0$, the empty list has union
$\varnothing$.

For a given $U$, let $u_i(U)$ count the choices of $A_x$ together
with the traces of the $i$ entries that contain $y$ and omit $x$.
The core ideal $A_x$ must contain $U$. Once $A_x$ is chosen, there
are $s(A_x)^i$ lists of traces, so
\[
 u_i(U)=\sum_{A_x\supseteq U}s(A_x)^i .
\]
Independently, $u_j(U)$ counts the choices of $A_y$ and the traces of
the $j$ entries that contain $x$ and omit $y$.
In particular, $u_0(U)$ counts the core ideals containing $U$.
Counting first by the attachments and then by the union of the $h$
traces gives the identity
\begin{equation}\label{eq:meet}
 \sum_{A_x,A_y\in\J(Q)} s(A_x)^i s(A_y)^j s(A_x\cap A_y)^h
    =\sum_{U\in\J(Q)} v_h(U)u_i(U)u_j(U).
\end{equation}
This identity holds for all nonnegative $i,j,h$. In the cube we need
only $i+j+h\le3$. We multiply each sum by $d^{3-i-j-h}$ for the
entries containing both new points and by the number of ways to assign
the three positions to the four cases. This gives the twenty terms of
the cubic expansion before combining terms related by symmetry.

The sums on the right of~\eqref{eq:meet} can be computed by sweeps
over the core ideals. For every core ideal $I$, the $s(I)^h$ ordered
lists of $h$ ideals inside $I$ can be grouped by their union, so
\[
 s(I)^h=\sum_{U\subseteq I} v_h(U).
\]
For instance, of the $16$ ordered pairs of ideals inside $\{a,b\}$ in
Figure~\ref{fig:meet-sum}, $1$, $3$ and $3$ have union $\varnothing$,
$\{a\}$ and $\{b\}$, respectively. Subtraction leaves $9$ with union
$\{a,b\}$.
A \emph{downward zeta transform} replaces the value at each ideal by
the sum of the original values at all its subideals, including itself.
Applied to an array of ones, it gives $s$. Its inverse applied to
$s^h$ gives $v_h$. The \emph{upward zeta transform} sums over ideals
containing each ideal instead. Applied to $s^i$, it gives $u_i$.

For the downward transform the sweep visits the $m$ points of the core
in a linear extension, so that each point follows all its predecessors.
At point $q$ it adds the value at each ideal $I$ omitting $q$ to the
value at $I\cup\{q\}$ whenever that set is an ideal. On the two-point
antichain the entries in Figure~\ref{fig:meet-sum} are ordered as
$\varnothing,\{a\},\{b\},\{a,b\}$. Starting with four ones, the step for $a$ gives $(1,2,1,2)$ and the
step for $b$ gives $(1,2,2,4)$, the four values of $s$.
In general, if $I\subseteq J$,
the initial value at $I$ reaches $J$ exactly once. The points of
$J\setminus I$ must be added in the order of the sweep, and every
intermediate set is an ideal. Reversing the operations and subtracting
gives the inverse transform. Reversing the point order and the direction
of the additions gives the upward transform.

Each of the $m$ steps visits at most $d$ ideals, so a sweep takes
$O(md)$ additions or subtractions~\cite{BHKKNP}.
Since the cubic expansion uses a fixed number of sweeps, $H_2(Q)$
takes $O(md)$ arithmetic operations once the ideal lattice is built.
The implementation uses a $2^m$-entry index from subsets to ideals
and at most $md$ directed edges between ideals. The arithmetic bound
excludes construction of the ideal lattice and generation of the core.

\subsection{Three ideal traces on the smaller cores}\label{sec:three}

The counts that correct for repeated pairs in Proposition~\ref{prop:minima}
have $r\ge3$ specified minima. On a core with $d$ ideals, each new
point has $d$ possible attachments, giving $d^r$ choices in all. The
number of ideals we select from the extended poset, however, is always
three. We can therefore count in a different order. First we fix the
part of each ideal $E_i$ that lies in the core, its \emph{trace}
$I_i=E_i\cap Q$ for $i=1,2,3$. Then, for each new point, we count
where it can be attached and which of the three ideals can contain it.
Write $L=\J(Q)$ for the ideal lattice of the core. For $U\in L$, the number of core ideals
containing $U$ is $t(U)=|\{D\in L:U\subseteq D\}|$. For each new minimal
point, the set $S\subseteq\{1,2,3\}$ records the indices $i$ for which
$E_i$ omits that point.
None of the traces $I_a$ for $a\in S$ can then meet its upper neighborhood.
The complement of that neighborhood can be any core ideal containing their
union, giving $t(\bigcup_{a\in S}I_a)$ choices. Summing over all eight $S$
counts every choice for this one minimum. Its attachment and memberships
can now be chosen independently for each of the $r$ marked points. Therefore
\begin{equation}\label{eq:trace}
 H_r(Q)=\sum_{I_1,I_2,I_3\in L}
   \left[\sum_{S\subseteq\{1,2,3\}}
     t\!\left(\bigcup_{a\in S} I_a\right)\right]^r .
\end{equation}
The empty union is the empty ideal and contributes $t(\varnothing)=d$.
Nothing in this argument requires $r\ge3$, so~\eqref{eq:trace} also gives
a second way to check the two-minimum formula.

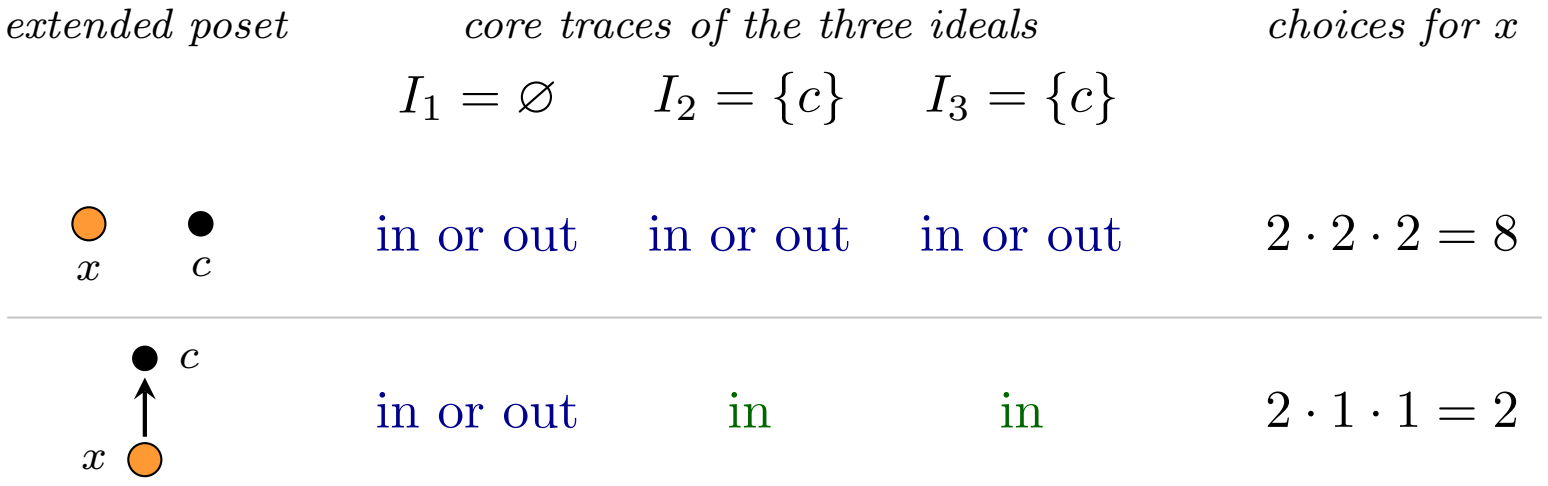
\begin{figure}[tbp]
\centering
\begin{tikzpicture}[x=1cm,y=1cm,>=stealth,
  pt/.style={circle,fill=black,inner sep=1.7pt},
  mn/.style={circle,draw=black,fill=orange!80,inner sep=2.2pt},
  rel/.style={->,thick,shorten >=1pt,shorten <=1pt},
  free/.style={font=\small,blue!55!black}, forced/.style={font=\small,green!40!black},
  every label/.style={font=\scriptsize}]
  \node[font=\scriptsize\itshape] at (0,1.55) {extended poset};
  \node[font=\scriptsize\itshape] at (4.0,1.55) {core traces of the three ideals};
  \node[font=\scriptsize\itshape] at (8.25,1.55) {choices for $x$};
  \foreach \x/\name in {2.2/{I_1=\varnothing},4.0/{I_2=\{c\}},5.8/{I_3=\{c\}}}
    \node[font=\small] at (\x,1.08) {$\name$};
  \node[mn,label=below:$x$] at (-0.37,0.25) {};
  \node[pt,label=below:$c$] at (0.37,0.25) {};
  \foreach \x in {2.2,4.0,5.8} \node[free] at (\x,0.19) {in or out};
  \node[font=\small] at (8.25,0.19) {$2\cdot2\cdot2=8$};
  \draw[gray!45] (-0.91,-0.37)--(9.24,-0.37);
  \node[mn,label=left:$x$] (x) at (0,-1.31) {};
  \node[pt,label=right:$c$] (c) at (0,-0.64) {};
  \draw[rel] (x)--(c);
  \node[free] at (2.2,-0.98) {in or out};
  \foreach \x in {4.0,5.8} \node[forced] at (\x,-0.98) {in};
  \node[font=\small] at (8.25,-0.98) {$2\cdot1\cdot1=2$};
\end{tikzpicture}
\caption{An ordered triple of ideals $(E_1,E_2,E_3)$ of the extended poset
has traces $I_i=E_i\cap Q$ on the one-point core $Q=\{c\}$. Here $E_1$
omits $c$, while $E_2$ and $E_3$ contain it. If $x$ is incomparable with
$c$ (top row), each $E_i$ can include or omit $x$. If $x<c$ (bottom row),
$E_2$ and $E_3$ must contain $x$. This gives $8+2=10$ choices for the
attachment of $x$ and its membership in the three ideals. Each of the $r$
specified minimal points has these ten choices independently, giving $10^r$
for this triple of traces.}
\label{fig:traces}
\end{figure}

\paragraph{The one-point core again.} If exactly $k$ of the three traces
contain $c$, there are eight choices of memberships for a new minimum
incomparable to $c$. If it lies below $c$, the $k$ ideals containing $c$
must contain it, leaving $2^{3-k}$ choices. Figure~\ref{fig:traces} gives
$8+2=10$ when $k=2$. Summing over all ordered triples of traces on this core gives
\[
 H_r(\{c\})=16^r+3\cdot12^r+3\cdot10^r+9^r .
\]
At $r=2$ this is $1069$ again. This time the terms group the configurations
by the three traces, whereas Figure~\ref{fig:two-minima} groups them by the
two attachments.

For a fixed third trace $I_3=Y$, the function $g(X)=t(X)+t(X\cup Y)$
groups the terms in the bracket in~\eqref{eq:trace} into the sum
$g(\varnothing)+g(I_1)+g(I_2)+g(I_1\cup I_2)$.
Grouping the constant $g(\varnothing)$ with the last term leaves three
summands, so the expansion of the $r$th power has $\binom{r+2}{2}$ monomials.
For fixed $Y$, the order-dual of
\eqref{eq:meet} evaluates their double sums, with upward and downward
transforms interchanged and unions in place of intersections. Each $Y$ takes
$O(rmd+r^2d)$ arithmetic operations, so the full core takes
$O((rm+r^2)d^2)$. The arrays of transformed powers occupy $O(rd)$ entries,
in addition to the ideal lattice and its indexing. We use this formula for
$r\ge4$, which covers all core sizes through thirteen.

\subsection{The fourteen-point case}\label{sec:fourteen}

The first correction to the pair count requires $F_3(17)$, which uses
fourteen-point cores. With three new
points and three ideals, there are nine decisions about whether an
ideal contains a new point. We record them in a $3$-by-$3$ matrix.
Each column gives the omission set $S$ from~\eqref{eq:trace} for one
new point. Grouping matrices that differ only by the order of their
rows or columns reduces the number of counts needed on each core.
Row $i$ corresponds to the ideal $E_i$, column $j$
to the new point $x_j$, and the entry is one precisely when $x_j\notin E_i$.
There are $2^9=512$ binary matrices. For a given matrix the remaining
choices are the three traces $I_i=E_i\cap Q$ and the three core ideals $J_j$
complementary to the upper neighborhoods of the $x_j$ in $Q$. A one in cell
$(i,j)$ imposes the condition $I_i\subseteq J_j$. A zero imposes no
condition. In the corresponding bipartite graph $B$, row $i$ and column
$j$ are joined by an edge exactly when entry $(i,j)$ is one. Each vertex
receives a core ideal, and $h_B(L)$ counts the assignments that satisfy
all the edge conditions.
The contribution sought is
\begin{equation}\label{eq:graphs}
 H_3(Q)=\sum_{B\subseteq K_{3,3}}h_B(\J(Q)).
\end{equation}
For the matrix with no ones the six ideals are arbitrary, giving $d^6$.
For a single one there are $\sum_{I\in L}t(I)$ ways to choose the two
incident ideals, and $d^4$ choices for the other four. A leaf in any larger
graph can be summed out by exactly this operation, keeping the ideal at its
neighbor fixed.

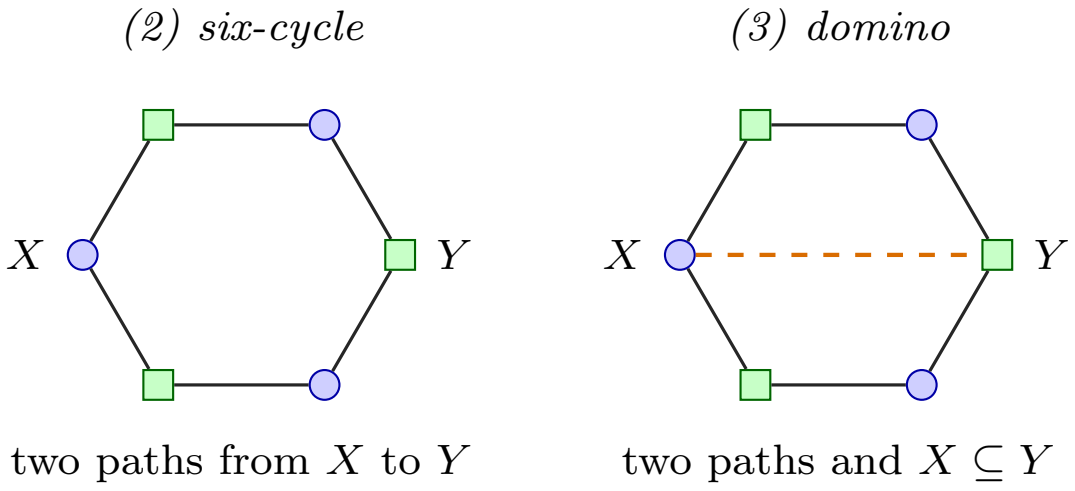
\begin{figure}[tbp]
\centering
\begin{tikzpicture}[x=1cm,y=1cm,>=stealth,
  src/.style={circle,draw=blue!65!black,fill=blue!19,minimum size=5.6pt,inner sep=0pt},
  dst/.style={rectangle,draw=green!40!black,fill=green!22,minimum size=5.6pt,inner sep=0pt},
  edge/.style={black!85,semithick},
  hd/.style={font=\scriptsize\itshape}, lab/.style={font=\scriptsize}]
  \node[hd] at (0,1.65) {(1) one omission pattern};
  \node[font=\small] at (0,0.20) {$\begin{array}{c|ccc}
    & J_1 & J_2 & J_3\\ \hline
    I_1 & 1 & 0 & 0\\[-1pt]
    I_2 & 1 & 1 & 0\\[-1pt]
    I_3 & 0 & 0 & 1
  \end{array}$};
  \node[lab] at (0,-1.22) {$I_2\subseteq J_1\cap J_2$ in row $2$};
  \foreach \delta/\extra in {4.1/0,8.05/1}{
    \begin{scope}[shift={(\delta,0.16)}]
      \node[src,label=left:{\scriptsize$X$}] (x) at (-1.05,0) {};
      \node[dst] (v) at (-0.55,0.86) {};
      \node[src] (u) at (0.55,0.86) {};
      \node[dst,label=right:{\scriptsize$Y$}] (y) at (1.05,0) {};
      \node[src] (w) at (0.55,-0.86) {};
      \node[dst] (z) at (-0.55,-0.86) {};
      \draw[edge] (x)--(v)--(u)--(y)--(w)--(z)--(x);
      \ifnum\extra=1
        \draw[orange!85!black,dashed,thick] (x)--(y);
        \node[hd] at (0,1.49) {(3) domino};
        \node[lab] at (0,-1.38) {two paths and $X\subseteq Y$};
      \else
        \node[hd] at (0,1.49) {(2) six-cycle};
        \node[lab] at (0,-1.38) {two paths from $X$ to $Y$};
      \fi
    \end{scope}
  }
\end{tikzpicture}
\caption{Three specified minimal points and three ideals of the extended
poset. \textbf{(1)} Row $i$ carries the trace $I_i=E_i\cap Q$ of ideal
$E_i$ on the core $Q$. Column $j$ carries the core ideal $J_j$ consisting
of the points that are not above the $j$th marked point. A $1$ means that
$E_i$ omits this point, so $I_i\subseteq J_j$. Each edge of the graph
requires the ideal at its blue circle to be contained in the ideal at its
green square. \textbf{(2)} The six-cycle splits into two three-edge paths.
Fixing the ideals $X,Y$ at their common endpoints leaves independent choices
in the two interiors. \textbf{(3)} The domino has the same two
paths and one extra containment (dashed). These graphs account for six
and eighteen of the $512$ labeled patterns, respectively.}
\label{fig:rank-three}
\end{figure}

Permuting the three rows or the three columns preserves the count. The
$512$ matrices fall into $36$ classes under these permutations. In $34$
classes the edge conditions can be split recursively. For example, if two
left vertices have the same neighbors, those neighbors must contain the
\emph{union} of their ideals. Grouping pairs of ideals by that union leaves
one boundary ideal to carry forward. A downward zeta transform counts
pairs with union inside $K$ by multiplying the two counts for ideals inside
$K$. Its inverse gives the count for union exactly $K$. On the right the
same argument uses intersection and the upward transform. More generally, a part can be represented by one boundary ideal when
all its vertices with an outside neighbor have exactly the same outside
neighbors. Those vertices lie on one side of the bipartition, so their union
or intersection records the exterior conditions. The program tries the splits
of each vertex subset into two smaller parts. Products, unions, intersections
and sums over a comparable pair combine their entries. Checking these splits
on the $512$ matrices gives the stated classification.

The other two classes, drawn in Figure~\ref{fig:rank-three}, are a six-cycle
and a domino (two squares with a common edge). They occur with multiplicities
six and eighteen. Both can be counted with the same array. A three-edge
path with core ideals $X$ and $Y$ at its left and right endpoints has the
form $X\subseteq V\supseteq U\subseteq Y$. Each core ideal $U\subseteq Y$
can be paired with any core ideal $V\supseteq X\cup U$. Thus the
number of fillings is
\[
 b(X,Y)=\sum_{U\subseteq Y}t(X\cup U).
\]
For fixed $X$ this is a single downward zeta transform. Two internally
disjoint paths between the same endpoints form the cycle, so the internal
choices give $b(X,Y)^2$. Adding the edge $X\subseteq Y$ produces the domino.
The total contribution of these two classes to~\eqref{eq:graphs} is
\begin{equation}\label{eq:residual}
 6\sum_{X,Y\in L} b(X,Y)^2
 \;+\;18\sum_{\substack{X,Y\in L\\X\subseteq Y}} b(X,Y)^2 .
\end{equation}
A fixed number of transforms computes the first $34$ classes. One transform
per $X$ computes the two sums in~\eqref{eq:residual}. This takes $O(md^2)$
arithmetic operations on a connected core. If $Q$ has components $Q_i$,
an ideal of $Q$ is determined by one ideal of each $Q_i$, and inclusion
can be tested separately on each component. Hence
$h_B(\J(Q))=\prod_i h_B(\J(Q_i))$. The multiplication is done for each given $B$
before summing over the matrices in~\eqref{eq:graphs}. This saves the
full-lattice transform on, for example, the fourteen-point antichain, which
has $16{,}384$ ideals but consists of fourteen one-point components.

\section{Computation and validation}\label{sec:computation}

\subsection{The sweep}\label{sec:sweep}

The formulas above give $H_r(Q)$ for one core at a time. To obtain
$F_r(17)$ we sum these contributions over all core shapes of size
$m=17-r$, weighting each by the number of orders of that shape on the
$m$ remaining points, as in~\eqref{eq:core}. We used \texttt{genposetg}
from nauty 2.8.9 to generate one representative of each shape
\cite{BrinkmannMcKay,McKay98,nauty}. Its output can be partitioned
deterministically into disjoint blocks, or \emph{shards}. For each
representative the worker reads the directed graph, recovers the partial
order, finds the size of its automorphism group and lists its ideals.
For example, an antichain on $m$ points has $m!$ automorphisms and
contributes once to a labeled sum, while a chain has one automorphism
and contributes $m!$ times.

Algorithm~\ref{alg:harvest} accumulates three sums for each shard.
The first is the shard's contribution to $F_r(17)$. The other two
give checks with known answers. Adding the labeling weights alone
across all shards of size $m$ must give $P(m)$. Multiplying each weight
by $d(Q)^{20-m}$ before adding must give the previously known moment
$G(m,20-m)$.

\begin{algorithm}[!htbp]
\caption{Shard computation for core size $m$ and $r=17-m$ specified minima.}
\label{alg:harvest}
\vspace{2pt}\hrule\vspace{5pt}
\noindent
Parent count $c\gets0$\\
$(H_p,W_p,D_p)\gets(0,0,0)$ for each of the four production primes $p$\\
\textbf{For each} core $Q$ assigned to the shard\\
\hspace*{1.3em}$L\gets\J(Q)$, \quad $d\gets|L|$, \quad $w\gets m!/|\Aut Q|$\\
\hspace*{1.3em}\textbf{If} $r=2$, \quad $h\gets H_2(Q)$ by~\eqref{eq:meet}\\
\hspace*{1.3em}\textbf{If} $r=3$, \quad $h\gets H_3(Q)$ by~\eqref{eq:graphs} and~\eqref{eq:residual}\\
\hspace*{1.3em}\textbf{If} $r\ge4$, \quad $h\gets H_r(Q)$ by the transforms in Section~\ref{sec:three}\\
\hspace*{1.3em}\textbf{For each} production prime $p$\\
\hspace*{2.6em}$(H_p,W_p,D_p)\gets(H_p+wh,\,W_p+w,\,D_p+wd^{r+3})\bmod p$\\
\hspace*{1.3em}$c\gets c+1$\\
\textbf{Output}\quad Shard index, parent count $c$ and the four triples $(H_p,W_p,D_p)$.
\vspace{4pt}\hrule
\end{algorithm}

The generator assigns each shard a fixed index, so a resumed job can
finish the shard under its original index. The final assembly
accepts one complete row for every index and checks that the index ranges
cover all sixteen core sizes. Table~\ref{tab:shards} gives their sizes. The
fifteen-point partition uses the same $307{,}200$ shard indices as the shard
table from our nineteen-point computation. Each index has the same parent count in both tables.

\begin{table}[tbp]
\centering
\begin{tabular}{@{}rrr@{}}
\toprule
Core size $m$ & Unlabeled cores & Shards\\
\midrule
$0$--$9$ & $202{,}681$ & $10$\\
$10$ & $2{,}567{,}284$ & $8$\\
$11$ & $46{,}749{,}427$ & $64$\\
$12$ & $1{,}104{,}891{,}746$ & $512$\\
$13$ & $33{,}823{,}827{,}452$ & $32{,}768$\\
$14$ & $1{,}338{,}193{,}159{,}771$ & $131{,}072$\\
$15$ & $68{,}275{,}077{,}901{,}156$ & $307{,}200$\\
\midrule
Total & $69{,}648{,}249{,}299{,}517$ & $471{,}634$\\
\bottomrule
\end{tabular}
\caption{The generator partition for $G(17,3)$. A core of size $m$ stands
for all ways to attach $17-m$ specified minima. Each size from zero through
nine occupies one shard. The empty poset at size zero contributes the case
of seventeen specified minima.}
\label{tab:shards}
\end{table}

\subsection{Residues and integer reconstruction}\label{sec:crt}

\begin{figure}[tbp]
\centering
\begin{tikzpicture}[x=1cm,y=1cm,>=stealth,
  bx/.style={draw=black!55,rounded corners=2pt,fill=blue!6,inner sep=4pt,
             align=center,font=\small},
  rs/.style={draw=black!55,rounded corners=1.5pt,fill=orange!10,inner sep=3.2pt,
             align=center,font=\small,minimum width=2.44cm},
  edge/.style={->,semithick,shorten >=1pt,shorten <=1pt},
  thinwire/.style={semithick,gray!65}]
  \node[bx] (input) at (0,0) {$8^3+6^3$\\$+6^3+5^3$};
  \foreach \idx/\p/\q/\y in {1/47/35/1.23,2/53/9/0.41,3/59/7/-0.41,4/61/32/-1.23}{
    \node[rs] (r\idx) at (3.50,\y) {$\q\bmod\p$};
  }
  \draw[thinwire] (input.east)--(1.70,0);
  \draw[thinwire] (1.70,-1.23)--(1.70,1.23);
  \foreach \idx/\y in {1/1.23,2/0.41,3/-0.41,4/-1.23}
     \draw[edge] (1.70,\y)--(r\idx.west);
  \node[bx] (pair1) at (8.60,0.82) {$35+47\cdot22=1069$};
  \node[bx] (pair2) at (8.60,-0.82) {$7+59\cdot18=1069$};
  \draw[thinwire] (r1.east)--(5.16,1.23)--(5.16,0.41)--(r2.east);
  \draw[thinwire] (r3.east)--(5.16,-0.41)--(5.16,-1.23)--(r4.east);
  \draw[edge] (5.16,0.82)--(pair1.west);
  \draw[edge] (5.16,-0.82)--(pair2.west);
\end{tikzpicture}
\caption{Recovering the example from Figure~\ref{fig:two-minima} with
four small primes. From the top two residues, the answer must be
$35+47u$ and must leave remainder $9$ on division by $53$. The least
nonnegative solution has $u=22$. The bottom pair gives the same answer
using two different residues. Each of the four resulting posets has at most
eight ideals, so the sum cannot exceed $4\cdot8^3=2048$. Both pair
products, $47\cdot53=2491$ and $59\cdot61=3599$, exceed that bound.
For the shard sums, the assembler uses three primes whose product exceeds
the corresponding upper bound.}
\label{fig:residues}
\end{figure}
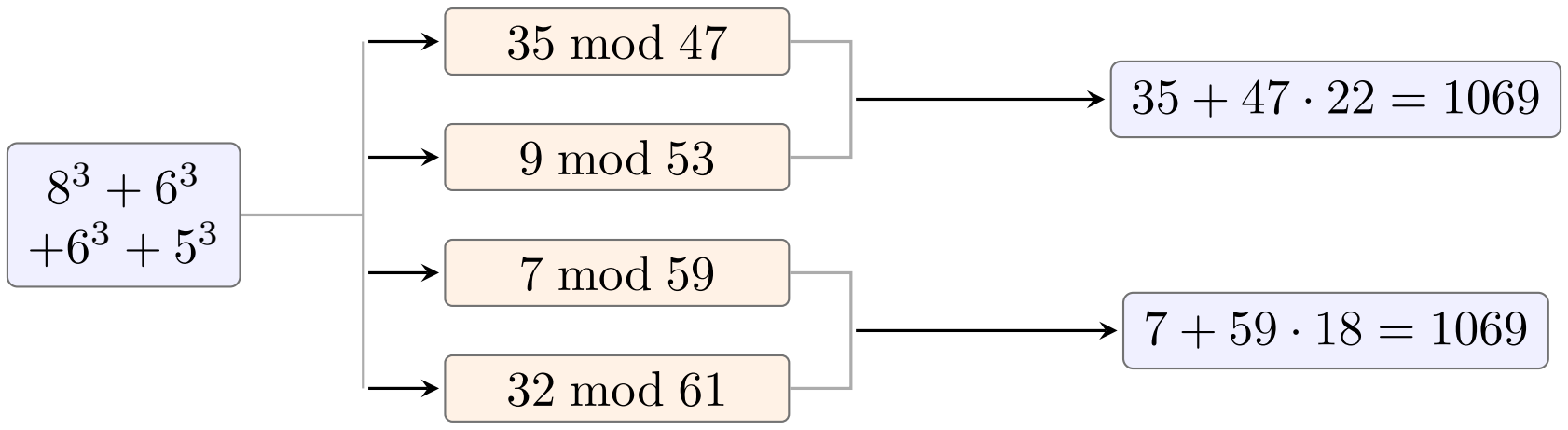

One shard contains contributions from many cores. To avoid carrying a large
integer through the inner loop, we accumulate residues separately for the
four primes used in the nineteen-point sweep,
\[
\begin{array}{ll}
 p_0=2{,}305{,}843{,}009{,}213{,}693{,}951, &
 p_1=2{,}305{,}843{,}009{,}213{,}693{,}921,\\
 p_2=2{,}305{,}843{,}009{,}213{,}693{,}907, &
 p_3=2{,}305{,}843{,}009{,}213{,}693{,}723 .
\end{array}
\]
A core admits at most $2^{mr}$ attachments, each with at most $2^{51}$ ordered triples of
ideals. Here $m+r=17$, so $mr\le72$ and $H_r(Q)\le2^{123}$ fits in
128 bits. The worker reduces this value modulo each prime before multiplying
by the labeling weight.
The Chinese remainder theorem recovers a nonnegative integer uniquely from
its residues when an upper bound is smaller than the product of the primes
used. The marked sum counts labeled posets on seventeen points in which
the specified points are minimal, each with an ordered triple of its ideals.
There are at most
$P(17)2^{51}$ such objects in any whole stratum and therefore in any shard.
This bound is already smaller than the product of any three production
primes. The labeling weight and the diagonal sum also have prior bounds
from the published $P(m)$ and $G(m,20-m)$. The assembler reconstructed the
three sums in every row from three primes, checked their allowed ranges and
compared the result modulo the fourth prime with the fourth recorded residue.
Figure~\ref{fig:residues} illustrates the reconstruction on the one-point
core using four small primes.

After the run we also read the table six times, using only the columns
belonging to the chosen pair of primes in each pass. All six pairs recovered
the same $1{,}414{,}902$ integers, one marked sum, one weight and one diagonal
sum for each of the $471{,}634$ shards. The sharpness of the bound matters
here. Knowing after the fact that an integer is smaller than a pair product
does not certify from that pair alone that a larger representative was
impossible. For the weight, the parent count times $m!$ bounds each row.
For the diagonal, the least nonnegative representatives already sum to the
published diagonal at each size, so increasing even one of them is
impossible. For the marked sum we used bounds on the numbers of core ideals
containing the three traces in~\eqref{eq:trace}. Independent congruences
settled the remaining $95$ rows.

For a concrete instance of the latter argument, four ten-point rows admit
higher representatives if only their separate size bounds are used. For a
fixed prime-pair product $M$, increasing any of their values adds a
nonnegative multiple of $M$ to the stratum sum. The bounds permit at most
$11M$ in total. A $5$-cycle on the ten core points acts on the marked
configurations. Its nonfixed orbits have size five. In a fixed configuration
the five points are mutually incomparable and have identical relations to
every point outside the cycle. Each of the three chosen ideals contains
either all five points or none of them. Collapsing them to a single point
gives exactly the corresponding configurations on six core points, with
the same seven specified minima.
This supplies the expected residue of the ten-point subtotal modulo five.
A $7$-cycle gives its residue modulo seven from four-point cores in the same
way. Both agree with the least representatives. The excess would thus be
$KM$, with $0\le K\le11$ and $35\mid K$ because $\gcd(35,M)=1$.
It follows that $K=0$. The verifier includes the bounds and the small-core
enumerations for all six affected sizes.

All four residues use the same value of $H_r(Q)$ for each core. An
error in that value could therefore survive reconstruction. We also
tested the formulas for $H_r(Q)$ by counting the same objects in
other ways.

\subsection{Independent checks}\label{sec:validation}

\paragraph{Direct enumeration.}
Enumerating the labeled posets through six points and counting ordered
triples of their ideals reproduces the marked-minimum formula at each size,
including \eqref{eq:threecheck}. For the seventeen-point calculation we
separately generated cores through eight points, enumerated the triples of core ideals in
\eqref{eq:trace} and summed with exact integers. The marked, weight and
diagonal subtotals all agree at these nine sizes. On complete smaller
computations the production kernel recovers $P(10)$ through $P(14)$.
At thirteen and fourteen points the one-point insertion of~\cite{Ayala19}
and the marked-minimum computation produce the same cubic moments.
For example, both give $G(11,3)=999{,}208{,}523{,}732{,}653{,}011{,}302$
on the way to $P(14)$.

\paragraph{The two largest core sizes.}
At fourteen and fifteen points we checked selected cores by counting
attachments and the memberships of the marked points in the three chosen
ideals independently of the transforms. The cores
include a chain, an antichain, a chain with an isolated point, a fork
without any nontrivial symmetry and its dual. For an antichain core, the
membership of a core point in each trace $I_i$ and in each attachment
ideal $J_j$ can be recorded by zeros and ones. For a fixed matrix of
omissions these choices are independent across the core points. Raising
the number of admissible choices for one point to the power $m$ and
summing over the matrices gives an independent count for the antichain.
For example,
\[
 H_3(\text{fourteen-point antichain})
     =23{,}148{,}661{,}127{,}446{,}397{,}892{,}840{,}667 .
\]
At fifteen points, all $307{,}200$ shard parent counts match the corresponding
entries in the historical table. The fourth moment of the
one-point insertions recorded in that table also gives an upper bound on the
two-minimum contribution of \emph{each} fifteen-point shard. Its derivation
and the comparisons are included with the data.

\paragraph{Lower moments and labeling weights.}
Summing the workers' second and third outputs gives $P(m)$ and $G(m,20-m)$
for every $m=0,\ldots,15$. All agree with the published histogram totals.
This tests two features used also by the marked calculation, the labeling
weight and the number of ideals of each generated core. The same
historical inputs in~\eqref{eq:reduction} reproduce $P(17),P(18),P(19)$,
and the Stirling transform recovers the published $T(19)$.

\paragraph{Predicted congruences.}
Tuffal's signed-Stirling congruence~\cite[Corollary~4.15 and
Tables~4--5]{Tuffal} predicts residues using only counts on fewer points. In
particular, his prediction for the twenty-point count and his separate
prediction for the new cubic moment are
\begin{align}
 P(20)&\equiv 613{,}844{,}017{,}419
    \pmod{670{,}442{,}572{,}800},\label{eq:tuffal}\\
 G(17,3)&\equiv 2{,}287{,}685{,}078
    \pmod{8{,}821{,}612{,}800}.\label{eq:tuffalg}
\end{align}
The first modulus is $20!/10!$, and the second is $17!/8!$. Both
observed remainders agree. Counting fixed posets for two disjoint $7$-cycles
and four disjoint $5$-cycles gives two further tests,
$P(20)\equiv3\pmod {49}$ and $P(20)\equiv219\pmod {625}$.
The accompanying certificate evaluates the fixed counts. A residue for
$G(17,3)$ modulo $M$ gives one for $P(20)$ modulo $1140M$ by
\eqref{eq:affine}. Taking the intersection of this condition with
\eqref{eq:tuffal} and the two prime-power tests gives
\[
 P(20)\equiv185{,}655{,}994{,}110{,}219
     \pmod{351{,}982{,}350{,}720{,}000},
\]
as observed. These moduli share factors, so the combined modulus is their
least common multiple.

\section{Results}\label{sec:results}

Adding the reconstructed marked sums from all shards of one core size
$m$ gives one entry of Table~\ref{tab:marked}, the count $F_{17-m}(17)$.
Proposition~\ref{prop:minima} combines these sixteen entries with the
known contribution from posets with a unique minimal point. The resulting
moment $G(17,3)$ and the counts $P(20)$ and $T(20)$ are given in
Table~\ref{tab:results}.

\begin{table}[!htbp]
\centering
\small
\begin{tabular}{@{}ll@{}}
\toprule
Quantity & Value\\
\midrule
$G(17,3)$ & $18539029019606797121385291203257246065878$\\
$P(20)$ & $2318349898859360533546006682188851320190219$\\
$T(20)$ & $2444993644239788020763559347254270305422234$\\
\bottomrule
\end{tabular}
\caption{The cubic moment of the ideal count on seventeen labeled points
(\texttt{A397764}), the number of labeled posets on twenty points
(\texttt{A001035}), and the number of labeled topologies on twenty points
(\texttt{A000798}). Both twenty-point counts have $43$ decimal digits.}
\label{tab:results}
\end{table}

\begin{table}[!htbp]
\centering
\small
\begin{tabular}{@{}rrr@{}}
\toprule
Specified minima $r$ & Core size $m$ & $F_r(17)$\\
\midrule
$2$ & $15$ & $1203121913608448979774912960629696774935$ \\
$3$ & $14$ & $268327839536950764246913778765900028733$ \\
$4$ & $13$ & $54276377903814455661362695809049272295$ \\
$5$ & $12$ & $9877541952753482035506985582845352957$ \\
$6$ & $11$ & $1600312798806731847402191732137457335$ \\
$7$ & $10$ & $227275011696883682147922779870681653$ \\
$8$ & $9$ & $27607932135083989824246541079334295$ \\
$9$ & $8$ & $2756160182908772696453803217070877$ \\
$10$ & $7$ & $211833714098096605321993946706535$ \\
$11$ & $6$ & $11265770127058639411756530280213$ \\
$12$ & $5$ & $349881552566829905098264348135$ \\
$13$ & $4$ & $5023793240278212166278133837$ \\
$14$ & $3$ & $26329382369514590314870735$ \\
$15$ & $2$ & $42436965177483407105773$ \\
$16$ & $1$ & $19033249870583512705$ \\
$17$ & $0$ & $2251799813685248$ \\
\bottomrule
\end{tabular}
\caption{The marked cubic moments on seventeen labeled points. For a fixed
set of $r$ points, the entry sums $d(P)^3$ over labeled posets $P$ in
which all $r$ points are minimal. Its coefficient in~\eqref{eq:minima} is
$(-1)^r(r-1)\binom{17}{r}$.}
\label{tab:marked}
\end{table}

For example, the row $r=2$ counts the ways to choose a poset in which two
\emph{particular} points are minimal and then choose an ordered triple of
its ideals. Its coefficient $\binom{17}{2}=136$
in~\eqref{eq:minima} enters only after all the fifteen-point shards have been
added. At the other end $F_{17}(17)=2^{51}$, since the seventeen marked
points must form an antichain. The contribution of posets with a unique
minimum, obtained independently from the sixteen-point moments, is
\[
  17\sum_{j=0}^3\binom3jG(16,j)
    =91{,}070{,}416{,}674{,}251{,}729{,}923{,}002{,}702{,}064{,}053{,}748{,}121.
\]
For posets with at least two minimal points, the signed sum of the
sixteen entries in Table~\ref{tab:marked} is
\[
 \sum_{r=2}^{17}(-1)^r(r-1)\binom{17}{r}F_r(17)
 =18{,}447{,}958{,}602{,}932{,}545{,}391{,}462{,}288{,}501{,}193{,}192{,}317{,}757 .
\]
The sum of these two numbers is the count of quadruples $G(17,3)$
in Table~\ref{tab:results}.

Equation~\eqref{eq:affine} gives $P(20)$ immediately from the first row of Table~\ref{tab:results}.
In the Stirling transform for $T(20)$, the term with twenty blocks is
$P(20)$, since $S(20,20)=1$. It counts the spaces in which every pair
of distinct points is distinguished by an open set. Partitioning the twenty points
into at most nineteen blocks adds precisely
\[
 \sum_{k=0}^{19}S(20,k)P(k)=\topoffset .
\]
These are the topologies in which at least two of the twenty points belong
to exactly the same open sets, just as in the two-point example of the introduction.

In a simultaneous and independent calculation, Sunghyeon Jo~\cite{Jo20}
used a different method to determine $P(20)$ and $T(20)$. Jo counts
seventeen-point posets together with an ordered triple of ideals whose
union is the whole poset. Removing one or two whole levels, or a longest
chain, leaves at most eleven points. For each smaller poset, the method
counts the ways to reinsert the removed points and extend the three ideals
so that their union contains all seventeen points. The resulting values
of $P(20)$ and $T(20)$ agree exactly with our counts in
Table~\ref{tab:results}, providing a further check on the enumeration.

\section{Concluding remarks}

In the reduction for $P(20)$, the nineteen-point computation supplied
$G(16,4)$, leaving only $G(17,3)$ to be calculated here. For $P(21)$
the same reduction uses the moments $G(m,21-m)$. The published
histograms give these for $m\le15$. Beyond that range the formula
requires $G(16,5)$, $G(17,4)$ and $G(18,3)$.
The fourth moment on seventeen points requires the number of ordered
quadruples of ideals of each extended poset. Even at the same core size, the matrix
for three specified minima would then have twelve entries in place of nine.

\section*{Data availability}
The repository at \url{https://github.com/Rafael-Ayala/posets-and-topologies-20}
contains the source of the C++ kernels, the
complete residue table \path{data/shards.csv.gz}, and the Python verifier
\path{scripts/verify_residue_table.py}. The verifier reconstructs
Table~\ref{tab:results} from the residue table. The script
\path{scripts/audit_shard_crt.py} also supports reconstruction from a specified
pair of primes. The program \path{src/worked_example.py} reproduces the
example in~\eqref{eq:threecheck} separately. The histograms and sixteen-point moments
used here come from the repository for our nineteen-point computation~\cite{data19}.


\end{document}